\documentclass[preprint,12pt]{elsarticle}

\usepackage{amsmath,amssymb,amsthm,mathtools,bm}
\usepackage{booktabs}
\usepackage{multirow}
\usepackage{array}
\usepackage{subcaption}
\usepackage{placeins,needspace}
\usepackage{algorithm}
\usepackage{algpseudocode}
\usepackage{enumitem}
\usepackage{xcolor}
\usepackage{hyperref}
\usepackage[nameinlink,noabbrev]{cleveref}

\biboptions{sort&compress}

\hypersetup{
  colorlinks=true,
  linkcolor=black,
  citecolor=green!45!black,
  urlcolor=black,
  pdfauthor={Zhaodong Xu, Bai Long, Xiaoying Dai, and Zhiqiang Sheng},
  pdftitle={An operator iteration method based on neural networks for solving elliptic problems to machine precision}
}

\numberwithin{equation}{section}
\allowdisplaybreaks
\newtheorem{theorem}{Theorem}[section]

\newtheorem{proposition}[theorem]{Proposition}
\newtheorem{corollary}[theorem]{Corollary}
\theoremstyle{definition}

\theoremstyle{remark}

\newcommand{\R}{\mathbb{R}}

\makeatletter
\providecommand{\theHALG@line}{}
\renewcommand{\theHALG@line}{\thealgorithm.\arabic{ALG@line}}
\def\ps@pprintTitle{%
  \let\@oddhead\@empty
  \let\@evenhead\@empty
  \let\@oddfoot\@empty
  \let\@evenfoot\@oddfoot
}
\makeatother

\begin{document}

\begin{frontmatter}

\title{An operator iteration method based on neural networks for solving elliptic problems to machine precision}

\author[iapcm]{Zhaodong Xu}
\ead{xuzhaodong_math@163.com}

\author[iapcm]{Bai Long}

\author[amss,ucas]{Xiaoying Dai}

\author[iapcm,pku]{Zhiqiang Sheng\corref{cor1}}
\ead{sheng_zhiqiang@iapcm.ac.cn}
\cortext[cor1]{Corresponding author.}

\affiliation[iapcm]{
  organization={National Key Laboratory of Computational Physics, Institute of Applied Physics and Computational Mathematics},
  city={Beijing},
  postcode={100088},
  country={China}}

\affiliation[amss]{
  organization={SKLMS, Academy of Mathematics and Systems Science, Chinese Academy of Sciences},
  city={Beijing},
  postcode={100190},
  country={China}}

\affiliation[ucas]{
  organization={School of Mathematical Sciences, University of Chinese Academy of Sciences},
  city={Beijing},
  postcode={100049},
  country={China}}

\affiliation[pku]{
  organization={HEDPS, Center for Applied Physics and Technology, and College of Engineering, Peking University},
  city={Beijing},
  postcode={100871},
  country={China}}

\begin{abstract}
Existing neural network-based methods for solving partial differential equations often suffer from unsatisfactory accuracy. To enable sustained improvement in accuracy, we propose an operator iteration (OI) method based on neural networks with steepest descent  for elliptic problems. We start from the  energy functional associated to the elliptic problems  and apply the steepest descent method  at the continuous operator level. At each iteration, we use a neural network-based method to generate a search direction, and then obtain the step size by   minimizing the energy functional along this direction. The direction is constructed by solving an auxiliary elliptic problem, which can avoid the accumulation of high-order spatial derivatives associated with direct residual directions.  Some existing methods, such as SNN, DGM, DRM, and PINN, can be used to solve these auxiliary  problems. We prove that both the energy functional and the  error decrease strictly. We also quantify how the accuracy of solving the auxiliary problem controls the one-step error reduction. We extend the procedure to a class of nonlinear elliptic problems by combining some linearization method. Numerical experiments for several  linear and nonlinear examples demonstrate the effectiveness of our method and show that the method can attain errors at the level of machine precision.
\end{abstract}


\end{frontmatter}

\section{Introduction}
\label{sec:introduction}

Elliptic partial differential equations  (PDEs) provide fundamental mathematical models for steady-state
diffusion, electrostatics, elastic equilibrium, and steady flow in porous media
\cite{gilbarg1983elliptic,evans2010partial}. Standard numerical approaches include finite difference,
finite element, finite volume, and spectral methods
\cite{leveque2007finite,brenner2008fem,eymard2000finite,shen2011spectral}.

In recent years, numerical methods that parameterize the unknown solution by neural networks have
developed rapidly. Physics-informed neural networks (PINNs) and the deep Galerkin method (DGM) evaluate
the governing-equation and boundary-condition residuals at interior and boundary sample points, and
determine the network parameters by minimizing the corresponding residual loss
\cite{raissi2019pinn,sirignano2018dgm}. The deep Ritz method (DRM) instead determines the network
parameters by minimizing the energy functional associated with the variational principle of the equation
\cite{e2018deepritz}. Weak adversarial networks (WANs) are based on the weak formulation, employ a second
neural network to represent test functions, and cast the solution process as a min--max optimization problem
\cite{zang2020wan}. These methods sample points directly in the computational domain without requiring a mesh or a high-dimensional tensor-product trial space.
Thus, they provide a mesh-free approach to solving PDEs, including those in high dimensions
\cite{wang2024practical,wang2024tensor,lin2025tnnmultiscale}.

Because training neural-network parameters entails nonconvex optimization, the numerical error often
remains on the order of $10^{-3}$--$10^{-4}$
\cite{rathore2024challenges,xu2025snn}. Achieving high accuracy with neural network-based methods therefore
remains an intrinsic challenge. A number of high-accuracy neural approaches have been developed. One
representative class first constructs a neural feature space and then determines the output coefficients by
linear least squares. The physics-informed extreme learning machine (PIELM) and its extensions
to domain decomposition and high-dimensional problems provide efficient collocation-based methods
for steady and time-dependent PDEs on complex domains
\cite{dwivedi2020pielm,dong2021localelm,wang2024highelm}. Randomized neural networks (RNNs) have
also been combined with Petrov--Galerkin and discontinuous Galerkin methods
\cite{shang2023rnnpg,sun2024lrnndg}. The random feature method (RFM) combines random features with a
partition of unity (PoU) and solves the resulting weighted least-squares problem
\cite{chen2022rfm}. Transferable neural networks (TransNet) use neuron reparameterization and parameter
selection criteria to construct transferable shallow neural feature spaces in advance
\cite{zhang2024transnet}. The subspace method based on neural networks (SNN) trains neural basis functions using
information from the governing equation and computes a least-squares solution in the resulting subspace
\cite{xu2025snn}. {For further work on these methods,
see~\cite{song2026acoustic,dai2026eigenvalue,zhou2026boundary,liu2026weakform,fu2026decomposition,liu2026positivity}.}

Another class of methods improve accuracy through enhanced representations and training strategies for
deep neural networks. Adaptive activation functions and Fourier feature mappings improve the representation
of high-frequency and multiscale components through trainable activation parameters and input encodings,
respectively \cite{jagtap2020adaptive,wang2021fourier,wu2026masnn}. Gradient-enhanced physics-informed
neural networks (gPINNs), residual-based adaptive sampling, and neural-tangent-kernel (NTK)-based adaptive
weighting improve accuracy by incorporating residual-gradient information, adapting the distribution of
collocation points, and balancing the training of different loss terms
\cite{yu2022gpinn,wu2023adaptive,wang2022ntk}. Multi-stage neural networks (MSNNs) and multi-level neural
networks (MLNNs) use the current residual to define auxiliary problems and successively train new
deep neural networks to compute corrections, reducing the error to machine precision in some examples
\cite{wang2024multistage,aldirany2024multilevel}. However, the error reduction achieved at successive stages depends on the quality with which the
auxiliary problem is solved. An insufficiently accurate correction may even degrade the current approximation.

The nonconvexity of neural-network training, the ill-conditioning of linear least squares systems, and the
stability of solving the auxiliary problems  can all have a substantial effect on accuracy. Establishing a
verifiable error-reduction mechanism together with a corresponding convergence theory is therefore central
to improving the reliability of neural-network-based methods for solving PDEs
\cite{mishra2023generalization,deryck2024numerical}. Existing analyses have established convergence of
minimizing sequences associated with PINNs for linear second-order elliptic and parabolic problems, as well
as error estimates for continuous and discrete strong and weak formulations from the perspective of
residual minimization \cite{shin2020convergence,shin2023residual}. For error control, Galerkin neural
networks adaptively construct neural-network trial spaces to progressively improve Galerkin approximations,
with an a posteriori error indicator and corresponding convergence analysis \cite{ainsworth2021galerkin}.
In addition, rigorous estimates for the training error, network size, number of samples, and solution
error have been obtained for Kolmogorov equations and incompressible Navier--Stokes equations
\cite{deryck2022kolmogorov,deryck2024navierstokes}. Despite these advances in error analysis and control,
existing neural-network algorithms typically cannot directly control the individual error components in
practical computations, especially the optimization error. Compared with conventional discretization
methods, which possess well-developed stability and convergence theories, many neural-network solution
procedures still lack a verifiable error-reduction mechanism.

In this work, we propose an operator iteration method based on neural networks with steepest descent (OI-SD)
for solving elliptic PDEs. 
We start from the  energy functional minimization problems associated to the elliptic problems considered and apply the steepest descent method to the minimization problems  at the continuous operator level. At each iteration, we use a neural network-based method to generate a search direction,
and then obtain the step size by   minimizing the energy functional along this direction.
We obtain the direction through solving an auxiliary elliptic problem. 
This choice avoids the accumulation of high-order spatial derivatives that can arise
when the strong residual is used directly in successive updates. The auxiliary problem is solved
approximately by a neural network-based method, and its boundary condition is enforced exactly.
Many existing methods, such as SNN, DGM, DRM, and PINN,
can be used to solve these auxiliary problems. The main contributions are as follows:
\begin{itemize}
  \item We develop an operator iteration method that combines neural networks with steepest descent at the continuous operator level.
   We use the solution of the auxiliary problem to act as the search direction, and then obtain the step size by minimizing the energy functional along this  direction. 
      \item For symmetric, coercive elliptic problems, we prove that both the energy functional and the  error decrease strictly. We also quantify how the accuracy of solving the auxiliary problem controls the one-step error reduction.
  \item Numerical experiments cover   linear and nonlinear elliptic problems.
    The results demonstrate the effectiveness of {OI-SD} and show that the method can attain errors
    at the level of machine precision.
\end{itemize}

The remainder of the paper is organized as follows. We  introduce
some preliminaries in Section~\ref{sec:preliminaries}. We then propose the operator iteration method for linear elliptic problems and its extension version for nonlinear elliptic problems  in Section~\ref{sec:method}. 
In Section~\ref{sec:theory}, we present the theoretical analysis.
We then report some numerical experiments in Section~\ref{sec:numerical-experiments} and give some conclusions in Section~\ref{sec:conclusion}. 

\section{Preliminaries}
\label{sec:preliminaries}

\subsection{Model problem}

Let $\Omega\subset\R^d$ be a bounded domain with Lipschitz boundary. We consider the general Dirichlet
boundary-value problem
\begin{equation}
  \begin{cases}
    \mathcal L u(\bm x)=f(\bm x), & \bm x\in\Omega,\\
    u(\bm x)=g(\bm x), & \bm x\in\partial\Omega.
  \end{cases}
  \label{eq:model-problem}
\end{equation}
Here,
\begin{equation}
  \mathcal L u(\bm x)
  =-\nabla\cdot\bigl(\mathbf D(\bm x)\nabla u(\bm x)\bigr)+c(\bm x)u(\bm x)
  \label{eq:linear-elliptic-operator}
\end{equation}
is a second-order elliptic operator. We assume that
$\mathbf D\in L^\infty(\Omega;\R^{d\times d})$ is symmetric and uniformly positive definite,
$c\in L^\infty(\Omega)$, $f\in L^2(\Omega)$, and
$g\in H^{1/2}(\partial\Omega)$. 
For simplicity, we only consider the homogeneous boundary condition, i.e., the case 
$g=0$.
For any $w,v\in H_0^1(\Omega)$, define
\begin{align}
  a(w,v)
  &=\int_\Omega \mathbf D(\bm x)\nabla w(\bm x)\cdot\nabla v(\bm x)\,\mathrm d\bm x
    +\int_\Omega c(\bm x)w(\bm x)v(\bm x)\,\mathrm d\bm x,                \label{eq:bilinear-form}\\
  F(v)&=\int_\Omega f(\bm x)v(\bm x)\,\mathrm d\bm x.                     \label{eq:linear-form}
\end{align}
The weak formulation of problem~\eqref{eq:model-problem} is: Find
$u^\star\in H_0^1(\Omega)$ such that
\begin{equation}
  a(u^\star,v)=F(v),
  \qquad \forall v\in H_0^1(\Omega).
  \label{eq:weak-form}
\end{equation}
We assume that $a(\cdot,\cdot)$ is coercive on $H_0^1(\Omega)$. A sufficient condition is
$c(\bm x)\geq0$. Together with continuity, this assumption ensures that
problem~\eqref{eq:weak-form} admits a unique solution. The associated energy functional is
\begin{equation}
  J(v)=\frac12a(v,v)-F(v),
  \qquad v\in H_0^1(\Omega),
  \label{eq:energy-functional}
\end{equation}
and $u^\star$ is the unique minimizer of $J$ over $H_0^1(\Omega)$.

\subsection{Some existing neural-network methods for solving PDEs}
\label{sec:neural-solvers}

This subsection briefly reviews neural-network methods for solving PDEs. Although existing
neural network-based methods for solving PDE differ in their architectures and loss constructions, they generally follow the same computational procedure: Represent the approximate solution  by a parameterized network, construct a loss
 from the governing equation and boundary conditions and discrete it using interior and boundary
samples, and update the network parameters  by a gradient-based optimization algorithm. 

Let $u(\bm x;\theta)$ denote a
neural network with parameters $\theta$, and let
$X_\Omega=\{\bm x_i\}_{i=1}^{N_\Omega}\subset\Omega$ and
$X_{\partial\Omega}=\{\bm y_i\}_{i=1}^{N_{\partial\Omega}}\subset\partial\Omega$
be the interior and boundary collocation sets, respectively.  PINNs and
DGM construct the losses  from the strong form of the equation and boundary residuals  and minimize it by some optimization methods
\citep{raissi2019pinn,sirignano2018dgm}. For example, 
\begin{equation}
  \min_\theta\,\mathcal J_{\mathrm{NN}}(\theta),
  \label{eq:nn-minimization}
\end{equation}
where the  loss of PINN is
\begin{equation}
  \mathcal J_{\mathrm{NN}}(\theta)
  =\frac{1}{N_\Omega}\sum_{i=1}^{N_\Omega}
       \left|\bigl[\mathcal L u(\cdot;\theta)\bigr](\bm x_i)-f(\bm x_i)\right|^2
   +\frac{\lambda_b}{N_{\partial\Omega}}
     \sum_{i=1}^{N_{\partial\Omega}}
     \left|u(\bm y_i;\theta)-g(\bm y_i)\right|^2.
  \label{eq:nn-loss}
\end{equation}
Here, $\lambda_b>0$ is the boundary-loss weight, and the differential operator is typically evaluated
by automatic differentiation. Other methods construct the losses  from weak formulations or variational principles.
For example, the deep Ritz method uses a numerical quadrature approximation of the continuous energy
functional directly as its training objective. Further details can be found in \cite{e2018deepritz}.

The subspace method based on neural networks (SNN)  represents the solution as
\nopagebreak[3]
\begin{equation}
  u(\bm x;\vartheta,\bm\omega)
  =\sum_{j=1}^{M}\omega_j\varphi_j(\bm x;\vartheta),
  \label{eq:snn-ansatz}
\end{equation}
where $\vartheta$ specifies the basis functions
$\{\varphi_j(\cdot;\vartheta)\}_{j=1}^M$ and $\bm\omega$ contains the output coefficients.
In the first stage, the network parameters $\vartheta$ are trained. In the second
stage, the resulting basis functions are fixed, a linear system is assembled at the
interior and boundary collocation points, and $\bm\omega$ is computed by least squares.
Further details of the SNN method can be found in \cite{xu2025snn}.

\subsection{Steepest descent method for symmetric positive definite linear systems}
\label{sec:discrete-sd}

We briefly review the classical steepest descent method for symmetric positive definite linear
systems. For a detailed account, see \cite{saad2003iterative}.

Let $\mathbf A\in\R^{n\times n}$ be a symmetric positive definite matrix. The linear system
\begin{equation}
  \mathbf A\bm x=\bm b
  \label{eq:linear-system}
\end{equation}
is equivalent to minimizing the quadratic function
\begin{equation}
  \Psi(\bm x)=\frac12\bm x^{\mathsf T}\mathbf A\bm x-\bm b^{\mathsf T}\bm x,
  \qquad \bm x\in\R^n.
\end{equation}
Given an initial guess $\bm x_0\in\R^n$, define
$\bm r_k=\bm b-\mathbf A\bm x_k$. Since $\nabla\Psi(\bm x_k)=-\bm r_k$, the method moves
along $\bm r_k$ and selects the step size $\alpha$ that minimizes $\Psi$ on this line. For
$\bm r_k\neq\bm0$, the update is
\begin{equation}
  \bm x_{k+1}=\bm x_k+\alpha_k\bm r_k,
  \qquad
  \alpha_k=\arg\min_{\alpha\in\R}\Psi(\bm x_k+\alpha\bm r_k)
  =\frac{\bm r_k^{\mathsf T}\bm r_k}
         {\bm r_k^{\mathsf T}\mathbf A\bm r_k}.
  \label{eq:discrete-sd-step}
\end{equation}
Substitution of the optimal step size yields
\begin{equation}
  \Psi(\bm x_{k+1})-\Psi(\bm x_k)
  =-\frac12\frac{(\bm r_k^{\mathsf T}\bm r_k)^2}
                     {\bm r_k^{\mathsf T}\mathbf A\bm r_k}<0.
  \label{eq:discrete-sd-decrease}
\end{equation}
Thus, every nonzero-residual step strictly decreases the quadratic objective. The process is repeated
until convergence. A zero residual identifies the exact solution.
Given a relative-increment tolerance $\varepsilon_{\mathrm{sd}}>0$ and a maximum number of updates
$K_{\max}$, the iteration terminates when
\begin{equation}
  \frac{\lVert\bm x_{k+1}-\bm x_k\rVert_\infty}
       {\lVert\bm x_{k+1}\rVert_\infty}
  \leq\varepsilon_{\mathrm{sd}},
  \qquad\text{or}\qquad k+1=K_{\max}.
  \label{eq:discrete-sd-stopping}
\end{equation}

{The steepest descent method above is usually used for solving  finite-dimensional linear systems.
Descent and conjugate gradient methods have also been extended to function spaces for solving
operator equations~\citep{nashed1970steepest,daniel1967conjugate}.
For the construction of descent directions, Kar\'{a}tson and Farag\'{o}~\cite{karatson2003variable}
studied variable preconditioning in Hilbert spaces, where the choice of preconditioning operator
determines the corresponding inner product and gradient direction.
Feng et al.~\cite{feng2017preconditioned} developed a preconditioned steepest descent framework
in Hilbert spaces and applied it to nonlinear elliptic problems.
Further discussions of gradient construction in function spaces can be
found in~\cite{neuberger2010sobolev,karatson2012operator}.}
\section{An operator iteration method based on neural networks}
\label{sec:method}

Neural-network training supplies flexible approximations to PDE solutions, but does not by itself
provide a strict stepwise decrease of the energy functional or the approximation error. To address this issue,
we propose an operator iteration method  based on neural networks with steepest descent (OI-SD).
We formulate the iteration directly at the level of differential operators.
{The search direction is constructed by solving an auxiliary problem using neural network-based methods,
and the step size is determined by minimizing the energy functional along this direction.}

\subsection{General framework of the {operator iteration} method}
\label{sec:nss-framework}

Consider the energy-minimization problem
\begin{equation}
  \min_{v\in H_0^1(\Omega)}J(v),
  \qquad J(v)=\frac12a(v,v)-F(v).
  \label{eq:continuous-minimization}
\end{equation}
Starting from an initial approximation $u_0\in H_0^1(\Omega)$, we {iteratively} update the solution by
\begin{equation}
  u_{k+1}(\bm x;\Theta_{k+1})
  =u_k(\bm x;\Theta_k)+\alpha_kp_k(\bm x;\theta_{k+1}),
  \qquad \bm x\in\Omega.
  \label{eq:solution-update}
\end{equation}
Here $p_k(\cdot;\theta_{k+1})\in H_0^1(\Omega)$ is a nonzero search direction constructed 
by  using neural network-based methods, and $\alpha_k\in\R$ is the step size. The parameters $\theta_{k+1}$ specify the neural representation of the direction. The cumulative parameter set
\begin{equation}
  \Theta_k=(\Theta_0,\theta_1,\ldots,\theta_k;\alpha_0,\ldots,\alpha_{k-1}),
  \qquad k\geq1,
  \label{eq:accumulated-parameters}
\end{equation}
records the network parameters and step sizes from previous iterations. These quantities remain fixed when constructing the next direction.
In our implementation, $u_0(\bm x)=0$ and $\Theta_0=\varnothing$.
At iteration $k$, the neural network-based method is used to construct the direction
$p_k(\bm x;\theta_{k+1})$. The update~\eqref{eq:solution-update} then gives $u_{k+1}(\bm x;\Theta_{k+1})$.

For a given direction, the step size is chosen to minimize the energy functional along the corresponding
affine line:
\begin{equation}
  \alpha_k=\arg\min_{\alpha\in\R}
    J\bigl(u_k(\cdot;\Theta_k)+\alpha p_k(\cdot;\theta_{k+1})\bigr).
  \label{eq:abstract-line-search}
\end{equation}
To derive the step size, define the weak residual functional
\begin{equation}
  R_k(v)=F(v)-a\bigl(u_k(\cdot;\Theta_k),v\bigr),
  \qquad v\in H_0^1(\Omega),
  \label{eq:residual-functional}
\end{equation}
and set
$\phi_k(\alpha)=J\bigl(u_k(\cdot;\Theta_k)+\alpha p_k(\cdot;\theta_{k+1})\bigr)$.
The symmetry of $a(\cdot,\cdot)$ gives
\begin{align}
  \phi_k(\alpha)
  ={}&J\bigl(u_k(\cdot;\Theta_k)\bigr)
      -\alpha R_k\bigl(p_k(\cdot;\theta_{k+1})\bigr) \notag\\
     &+\frac{\alpha^2}{2}
       a\bigl(p_k(\cdot;\theta_{k+1}),p_k(\cdot;\theta_{k+1})\bigr).
  \label{eq:line-energy}
\end{align}
Differentiating with respect to the scalar $\alpha$, we obtain
\begin{align}
  \phi_k'(\alpha)
  &=-R_k\bigl(p_k(\cdot;\theta_{k+1})\bigr)
    +\alpha a\bigl(p_k(\cdot;\theta_{k+1}),p_k(\cdot;\theta_{k+1})\bigr), \notag\\
  \phi_k''(\alpha)
  &=a\bigl(p_k(\cdot;\theta_{k+1}),p_k(\cdot;\theta_{k+1})\bigr)>0.
  \label{eq:line-energy-derivative}
\end{align}
Thus, $\phi_k'(\alpha_k)=0$ determines the unique minimizer
\begin{equation}
  \alpha_k
  =\frac{R_k\bigl(p_k(\cdot;\theta_{k+1})\bigr)}
         {a\bigl(p_k(\cdot;\theta_{k+1}),p_k(\cdot;\theta_{k+1})\bigr)}.
  \label{eq:step-size}
\end{equation}

For sufficiently regular functions, Green's identity converts the numerator to a strong-form
expression. Since $p_k(\cdot;\theta_{k+1})$ vanishes on $\partial\Omega$,
\begin{align}
  a\bigl(u_k(\cdot;\Theta_k),p_k(\cdot;\theta_{k+1})\bigr) 
  =\int_\Omega
       \mathcal Lu_k(\bm x;\Theta_k)p_k(\bm x;\theta_{k+1})\,\mathrm d\bm x.
  \label{eq:green-identity-step}
\end{align}
Differential operators here and below act on the spatial variable, with all representation parameters
held fixed. Substitution into~\eqref{eq:step-size} yields
\begin{equation}
  \alpha_k=
  \frac{\int_\Omega
     \bigl(f(\bm x)-\mathcal Lu_k(\bm x;\Theta_k)\bigr)
          p_k(\bm x;\theta_{k+1})\,\mathrm d\bm x}
  {
   \int_\Omega \mathbf D(\bm x)\nabla p_k(\bm x;\theta_{k+1})
                    \cdot\nabla p_k(\bm x;\theta_{k+1})\,\mathrm d\bm x +\int_\Omega c(\bm x)p_k(\bm x;\theta_{k+1})^2\,\mathrm d\bm x.}
  \label{eq:strong-step-size}
\end{equation}

\subsection{Search directions based on steepest descent}
\label{sec:continuous-sd}

We first examine the residual direction, which is the continuous
counterpart of the direction used in the classical steepest descent method of Section~\ref{sec:discrete-sd}.
Assuming sufficient regularity for the pointwise differential expression to be defined, let
\begin{equation}
  r_k(\bm x;\Theta_k)=f(\bm x)-\mathcal Lu_k(\bm x;\Theta_k).
  \label{eq:strong-residual}
\end{equation}
However, this direction $r_k$ does not generally satisfy the homogeneous boundary condition. A further difficulty
arises from repeatedly differentiating neural approximations.

To see the latter issue, consider the formal sequence obtained by using the residual directly,
starting from an already available neural approximation $w_0(\bm x)=u_j(\bm x;\Theta_j)$:
\begin{equation}
  w_{\ell+1}(\bm x)
  =w_\ell(\bm x)+\tau_\ell\bigl(f(\bm x)-\mathcal Lw_\ell(\bm x)\bigr),
  \qquad \ell=0,1,\ldots.
  \label{eq:formal-residual-updates}
\end{equation}
The step sizes $\tau_\ell$ are spatially constant. Two such updates give
\begin{align}
  w_1(\bm x)&=(I-\tau_0\mathcal L)w_0(\bm x)+\tau_0f(\bm x), \notag\\*
  w_2(\bm x)&=(I-\tau_1\mathcal L)(I-\tau_0\mathcal L)w_0(\bm x)
       +\bigl((\tau_0+\tau_1)I-\tau_0\tau_1\mathcal L\bigr)f(\bm x).
  \label{eq:composed-differential-operators}
\end{align}
After $m$ updates, the representation can contain $\mathcal L^m w_0$ and hence spatial derivatives
of the starting network up to order $2m$. Evaluating the next residual can require derivatives up to
order $2m+2$.
For sufficiently smooth data and networks, these expressions are formally available, but computing
them through naively nested first-order automatic differentiation can incur a cost that grows
exponentially with derivative order \citep{bettencourt2019taylor}.

To address these difficulties, we use a preconditioned steepest descent direction.
With the elliptic operator $\mathcal L$ as the preconditioner, we determine a boundary-conforming direction
by solving an auxiliary elliptic problem. Specifically, let the ideal search direction $q_k({\bm x})$ satisfy
\begin{equation}
  \begin{cases}
    \mathcal Lq_k(\bm x)=r_k(\bm x;\Theta_k), & \bm x\in\Omega,\\
    q_k(\bm x)=0, & \bm x\in\partial\Omega.
  \end{cases}
  \label{eq:auxiliary-problem}
\end{equation}
Thus, the repeated application of the differential operator is replaced by
solving a new auxiliary problem. We approximate $q_k$ by  using neural network-based methods and enforce
the boundary condition to obtain $p_k(\bm x;\theta_{k+1})$.

Each auxiliary approximation is represented by a new network, with earlier networks held fixed.
Consequently, evaluating $\mathcal Lu_k$ or the auxiliary differential operator requires at most
second-order spatial derivatives of each constituent network. The number of constituent networks
can increase, but the required spatial derivative order does not accumulate with the update count.

\subsection{Algorithm}
\label{sec:nss-algorithm}

Let $\mathfrak S(\mathcal L,\tilde{f},g)$ denote a neural network-based method for solving an elliptic problem with operator
$\mathcal L$, right-hand side $\tilde{f}$, and Dirichlet boundary condition $g$. In the present implementation
we use SNN \cite{xu2025snn} to solve the auxiliary problem.
Other methods such as PINNs \cite{raissi2019pinn}{, DGM \cite{sirignano2018dgm},
and DRM \cite{e2018deepritz}} can be used without changing the outer update.

Before calling $\mathfrak S$, we normalize the right-hand side. For a nonzero residual, define
\begin{equation}
  \eta_k=
    \sqrt{\frac{1}{|\Omega|}\int_\Omega
                  |r_k(\bm x;\Theta_k)|^2\,\mathrm d\bm x},
  \qquad
  \widetilde r_k(\bm x;\Theta_k)=\frac{r_k(\bm x;\Theta_k)}{\eta_k}.
  \label{eq:normalized-residual}
\end{equation}
The  neural network-based method returns
\begin{equation}
  \widetilde v_k(\cdot;\widetilde\theta_{k+1})
    =\mathfrak S\bigl(\mathcal L,\widetilde r_k(\cdot;\Theta_k),0\bigr),
  \label{eq:neural-auxiliary-solve}
\end{equation}
an approximation to the solution of
\begin{equation}
  \begin{cases}
    \mathcal L\widetilde q_k(\bm x)=\widetilde r_k(\bm x;\Theta_k),
       & \bm x\in\Omega,\\
    \widetilde q_k(\bm x)=0, & \bm x\in\partial\Omega.
  \end{cases}
  \label{eq:normalized-auxiliary-problem}
\end{equation}
We then restore the original scale:
\begin{equation}
  v_k(\bm x;\theta_{k+1})
     =\eta_k\widetilde v_k(\bm x;\widetilde\theta_{k+1}).
  \label{eq:residual-rescaling}
\end{equation}
Here $\theta_{k+1}$ includes the rescaled output coefficients. {This rescaling is performed before
computing the step size.}

The  neural network-based method may enforce the boundary data only approximately.
{We impose the homogeneous Dirichlet condition by subtracting an interpolation of
the boundary values. Specifically, we construct $w_k$ such that $w_k=v_k$ on $\partial\Omega$ and set}
\begin{equation}
  p_k(\bm x;\theta_{k+1})
  =v_k(\bm x;\theta_{k+1})-w_k(\bm x;\theta_{k+1})
  =(\mathcal H_0v_k)(\bm x;\theta_{k+1}).
  \label{eq:search-direction}
\end{equation}
{For a hyperrectangle $\Omega=\prod_{i=1}^d(a_i,b_i)$, define the linear
Lagrange interpolation functions}
\begin{equation}
  \ell_{i,0}(x_i)=\frac{b_i-x_i}{b_i-a_i},
  \qquad
  \ell_{i,1}(x_i)=\frac{x_i-a_i}{b_i-a_i}.
  \label{eq:boundary-linear-functions}
\end{equation}
{In one dimension, the boundary interpolant is simply}
\begin{equation}
  w_k(x_1;\theta_{k+1})
  =\ell_{1,0}(x_1)v_k(a_1;\theta_{k+1})
   +\ell_{1,1}(x_1)v_k(b_1;\theta_{k+1}).
  \label{eq:hard-constraint-1d}
\end{equation}
{In arbitrary dimension, the same projection can be expressed by successive
one-dimensional interpolations. For a function $v(\bm x;\theta)$, define}
\begin{align}
  (\mathcal E_i v)(\bm x;\theta)
  ={}&\ell_{i,0}(x_i)v(x_1,\ldots,x_{i-1},a_i,x_{i+1},\ldots,x_d;\theta) \notag\\
    &+\ell_{i,1}(x_i)v(x_1,\ldots,x_{i-1},b_i,x_{i+1},\ldots,x_d;\theta),
  \qquad i=1,\ldots,d.
  \label{eq:boundary-face-interpolant}
\end{align}
\begin{equation}
  \mathcal H_0=(I-\mathcal E_d)\cdots(I-\mathcal E_1).
  \label{eq:hyperrectangle-hard-constraint}
\end{equation}
{Each factor removes the values on the two corresponding faces while preserving
zero values on the previously treated faces. Hence}
\begin{equation}
  (\mathcal H_0v)(\bm x;\theta)=0,\qquad \bm x\in\partial\Omega.
  \label{eq:hard-constraint-boundary}
\end{equation}
{Applying $\mathcal H_0$
to the rescaled approximation $v_k$ yields the search direction $p_k$.
Other exact boundary constructions based on distance functions or R-functions can also be used~\citep{sukumar2022boundary}.}
Previously computed parameters and step sizes are not retrained, and spatial differentiation
does not pass through earlier training procedures. Starting from $u_0=0$, the solution is given by
\begin{equation}
  u_k(\bm x;\Theta_k)=\sum_{j=0}^{k-1}\alpha_jp_j(\bm x;\theta_{j+1}).
  \label{eq:accumulated-neural-solution}
\end{equation}

After each update, we compute the relative increment
\begin{equation}
  \delta_k=
  \frac{\lVert u_{k+1}(\cdot;\Theta_{k+1})-u_k(\cdot;\Theta_k)\rVert_{L^\infty(\Omega)}}
       {\lVert u_{k+1}(\cdot;\Theta_{k+1})\rVert_{L^\infty(\Omega)}}.
  \label{eq:nss-relative-increment}
\end{equation}
The stopping  criterion is $\delta_k\leq\varepsilon_{\mathrm{lin}}$ or $k+1=K_{\max}$.
Algorithm~\ref{alg:nss-sd} summarizes the procedure. The integrals in its step-size and scaling
formulas are evaluated by numerical quadrature. Let $K$ denote the number of
completed updates, with $0\leq K\leq K_{\max}$.

\begin{algorithm}[!htbp]
  \small
  \caption{OI-SD for a linear elliptic problem}
  \label{alg:nss-sd}
  \begin{algorithmic}[1]
    \Require $\mathcal L$, $f$,
      tolerance $\varepsilon_{\mathrm{lin}}$, maximum updates $K_{\max}$.
    \Ensure Approximation $u_K(\bm x;\Theta_K)$.
    \State Set $u_0(\bm x)=0$ and $\Theta_0=\varnothing$.
    \For{{$k=0,\ldots,K_{\max}-1$}}
      \State Evaluate $r_k(\bm x;\Theta_k)=f(\bm x)-\mathcal Lu_k(\bm x;\Theta_k)$.
      \State \textbf{if} $r_k({\cdot};\Theta_k)=0$, \textbf{return} $u_k(\bm x;\Theta_k)$.
      \State Compute $\eta_k=
        \sqrt{\frac{1}{|\Omega|}\int_\Omega |r_k(\bm x;\Theta_k)|^2\,\mathrm d\bm x}$ and
        $\widetilde r_k(\bm x;\Theta_k)=\frac{r_k(\bm x;\Theta_k)}{\eta_k}$.
      \State {Use a neural network-based method to obtain} $\widetilde v_k(\bm x;\widetilde\theta_{k+1})$ {as an approximation to the solution of}
      \begin{equation*}
        \begin{cases}
          \mathcal L\widetilde q_k(\bm x)=\widetilde r_k(\bm x;\Theta_k),
             & \bm x\in\Omega,\\
          \widetilde q_k(\bm x)=0, & \bm x\in\partial\Omega.
        \end{cases}
      \end{equation*}
      \State Rescale to $v_k(\bm x;\theta_{k+1})=\eta_k\widetilde v_k(\bm x;\widetilde\theta_{k+1})$.
      \State Set $p_k(\bm x;\theta_{k+1})=\mathcal H_0v_k(\bm x;\theta_{k+1})$.
      \State \textbf{if} $p_k({\cdot};\theta_{k+1})=0$ or $R_k(p_k({\cdot};\theta_{k+1}))=0$,
        {report stagnation and} \textbf{return} $u_k(\bm x;\Theta_k)$.
      \State Compute $\alpha_k=\frac{R_k\bigl(p_k({\cdot};\theta_{k+1})\bigr)}{a\bigl(p_k({\cdot};\theta_{k+1}),p_k({\cdot};\theta_{k+1})\bigr)}$.
      \State Update $u_{k+1}(\bm x;\Theta_{k+1})=u_k(\bm x;\Theta_k)+\alpha_kp_k(\bm x;\theta_{k+1})$.
      \State Evaluate {$\delta_k=\frac{\lVert u_{k+1}({\cdot};\Theta_{k+1})-u_k({\cdot};\Theta_k)\rVert_{L^\infty(\Omega)}}
        {\lVert u_{k+1}({\cdot};\Theta_{k+1})\rVert_{L^\infty(\Omega)}}$}.
      \State \textbf{if} {$\delta_k\leq\varepsilon_{\mathrm{lin}}$}, \textbf{return} $u_{k+1}(\bm x;\Theta_{k+1})$.
    \EndFor
    \State \textbf{return} $u_{K_{\max}}(\bm x;\Theta_{K_{\max}})$.
  \end{algorithmic}
\end{algorithm}

\FloatBarrier
\subsection{Extension to nonlinear problems}
\label{sec:nonlinear-extension}

When the operator in problem~\eqref{eq:model-problem} is nonlinear, we use Picard linearization
to obtain linear  subproblems and apply {OI-SD} to solve them. Other suitable linearization
methods can also be used. For example, consider
\begin{equation}
  \begin{cases}
    \mathcal G(u)(\bm x)=f(\bm x), & \bm x\in\Omega,\\
    u(\bm x)=0, & \bm x\in\partial\Omega,
  \end{cases}
  \label{eq:nonlinear-extension-model}
\end{equation}
where
\begin{equation}
  \mathcal G(u)(\bm x)
  =-\nabla\cdot\bigl(\mathbf D(\bm x,u(\bm x))\nabla u(\bm x)\bigr)
     +c(\bm x,u(\bm x))u(\bm x)+\mathcal N(\bm x,u(\bm x)).
  \label{eq:nonlinear-operator}
\end{equation}
Let $\Theta^{(s)}$ denote the parameters of the current representation. Define
\begin{align}
  \mathcal L^{(s)} w(\bm x)
    ={}&-\nabla\cdot\bigl(\mathbf D(\bm x,U^{(s)}(\bm x;\Theta^{(s)}))
                          \nabla w(\bm x)\bigr) \notag\\*
       &+c(\bm x,U^{(s)}(\bm x;\Theta^{(s)}))w(\bm x), \notag\\*
  f^{(s)}(\bm x)
    ={}&f(\bm x)-\mathcal N\bigl(\bm x,U^{(s)}(\bm x;\Theta^{(s)})\bigr).
  \label{eq:picard-linearized-operator}
\end{align}
We apply Algorithm~\ref{alg:nss-sd} to the linear problem
\begin{equation}
  \begin{cases}
    \mathcal L^{(s)} w(\bm x)=f^{(s)}(\bm x), & \bm x\in\Omega,\\
    w(\bm x)=0, & \bm x\in\partial\Omega,
  \end{cases}
  \label{eq:nonlinear-picard}
\end{equation}
and denote the returned approximation by $U^{(s+1)}(\bm x;\Theta^{(s+1)})$.
The splitting is problem-dependent:
for example, $u^3$ can be placed in $\mathcal N$, whereas solution-dependent diffusion is included
in $\mathcal L^{(s)}$ through the frozen diffusion coefficient. We require each frozen bilinear form to be symmetric and coercive, so that Algorithm~\ref{alg:nss-sd} can be applied.

Let $\varepsilon_{\mathrm{nl}}$ {denote} the tolerance {for the} nonlinear iteration and $S_{\max}$ the maximum number of {nonlinear iterations}.
Define
\begin{equation}
  \delta_s^{\mathrm{nl}}=
  \frac{\lVert U^{(s+1)}(\cdot;\Theta^{(s+1)})-U^{(s)}(\cdot;\Theta^{(s)})\rVert_{L^\infty(\Omega)}}
       {\lVert U^{(s+1)}(\cdot;\Theta^{(s+1)})\rVert_{L^\infty(\Omega)}}.
  \label{eq:nonlinear-stopping-criterion}
\end{equation}
The iteration is terminated  when {$\delta_s^{\mathrm{nl}}\leq\varepsilon_{\mathrm{nl}}$} or {$s+1=S_{\max}$}.
{Let $S$ denote the number of completed nonlinear iterations, with $0\leq S\leq S_{\max}$.}
The detailed description is given in the following algorithm.

\begin{algorithm}[!htbp]
  \small
  \caption{OI-SD for a nonlinear elliptic problem}
  \label{alg:nonlinear-nss-sd}
  \begin{algorithmic}[1]
    \Require $\mathcal G$, $f$, $\mathfrak S$, $\mathcal H_0$, tolerances
      $\varepsilon_{\mathrm{lin}},\varepsilon_{\mathrm{nl}}$, limits $K_{\max},S_{\max}$.
    \Ensure {Approximation $U^{(S)}(\bm x;\Theta^{(S)})$.}
    \State Set $U^{(0)}(\bm x)=0$ and $\Theta^{(0)}=\varnothing$.
    \For{{$s=0,\ldots,S_{\max}-1$}}
      \State Form $\mathcal L^{(s)}$ and $f^{(s)}$ using~\eqref{eq:picard-linearized-operator}.
      \State Obtain $U^{(s+1)}(\cdot;\Theta^{(s+1)})$ by applying Algorithm~\ref{alg:nss-sd} to $(\mathcal L^{(s)},f^{(s)})$.
      \State Compute {$\delta_s^{\mathrm{nl}}$} from~\eqref{eq:nonlinear-stopping-criterion}.
      \State \textbf{if} {$\delta_s^{\mathrm{nl}}\leq\varepsilon_{\mathrm{nl}}$}, \textbf{return} $U^{(s+1)}(\cdot;\Theta^{(s+1)})$.
    \EndFor
    \State \textbf{return} $U^{(S_{\max})}(\cdot;\Theta^{(S_{\max})})$.
  \end{algorithmic}
\end{algorithm}
\FloatBarrier
\section{Theoretical results}
\label{sec:theory}

In this section, we give some theoretical results of our method.
First, we prove that the energy functional decreases strictly.

\begin{theorem}
  \label{thm:one-step-energy-decrease}
  Let $u_k(\cdot;\Theta_k)\in H_0^1(\Omega)$ and
  $p_k(\cdot;\theta_{k+1})\in H_0^1(\Omega)$ define an {OI-SD} update
  \eqref{eq:solution-update}, with $\alpha_k$ given by~\eqref{eq:step-size}.
  If $p_k(\cdot;\theta_{k+1})\neq0$ and
  $R_k\bigl(p_k(\cdot;\theta_{k+1})\bigr)\neq0$, then the energy functional decreases strictly:
  \begin{equation}
    J\bigl(u_{k+1}(\cdot;\Theta_{k+1})\bigr)-J\bigl(u_k(\cdot;\Theta_k)\bigr)<0.
    \label{eq:one-step-energy-decrease}
  \end{equation}
\end{theorem}

\begin{proof}
  Denote the energy difference by $\Delta J_k$. Expanding the quadratic energy along the
  search direction gives
  \begin{align}
    \Delta J_k
    ={}&-\alpha_k R_k\bigl(p_k(\cdot;\theta_{k+1})\bigr) +\frac{\alpha_k^2}{2}
          a\bigl(p_k(\cdot;\theta_{k+1}),p_k(\cdot;\theta_{k+1})\bigr).
    \label{eq:energy-decrease-expansion}
  \end{align}
  Substitution of~\eqref{eq:step-size} yields
  \begin{equation}
    \Delta J_k
    =-\frac{R_k\bigl(p_k(\cdot;\theta_{k+1})\bigr)^2}
            {2a\bigl(p_k(\cdot;\theta_{k+1}),p_k(\cdot;\theta_{k+1})\bigr)}.
    \label{eq:one-step-energy-identity}
  \end{equation}
  Coercivity makes the denominator positive, and the nonzero residual makes the numerator
  positive. Hence $\Delta J_k<0$.
\end{proof}

Then, we prove that the error decreases strictly.
\begin{theorem}
  \label{thm:one-step-error-decrease}
  Let $u^\star$ be the exact solution of~\eqref{eq:weak-form} with $g=0$, and define
  \begin{equation}
    e_k(\bm x;\Theta_k)=u^\star(\bm x)-u_k(\bm x;\Theta_k),
    \qquad \lVert v\rVert_a=a(v,v)^{1/2}.
    \label{eq:energy-error}
  \end{equation}
  Under the assumptions of Theorem~\ref{thm:one-step-energy-decrease}, the   error
  decreases strictly:
  \begin{equation}
    \lVert e_{k+1}(\cdot;\Theta_{k+1})\rVert_a
      -\lVert e_k(\cdot;\Theta_k)\rVert_a<0.
    \label{eq:one-step-error-decrease}
  \end{equation}
\end{theorem}

\begin{proof}
  Since $a(u^\star,v)=F(v)$ for every $v\in H_0^1(\Omega)$, the quadratic energy satisfies
  \begin{equation}
    J(w)-J(u^\star)=\frac12\lVert w-u^\star\rVert_a^2,
    \qquad w\in H_0^1(\Omega).
    \label{eq:energy-functional-error-relation}
  \end{equation}
  Applying this identity to the two consecutive approximations gives
  \[
    \lVert e_{k+1}(\cdot;\Theta_{k+1})\rVert_a^2
    -\lVert e_k(\cdot;\Theta_k)\rVert_a^2
    =2\left[J\bigl(u_{k+1}(\cdot;\Theta_{k+1})\bigr)
            -J\bigl(u_k(\cdot;\Theta_k)\bigr)\right]<0,
  \]
  where the strict inequality follows from Theorem~\ref{thm:one-step-energy-decrease}.
\end{proof}

{The chosen step size also makes the updated error orthogonal to the current search direction
in the energy inner product.} Indeed,
$R_k\bigl(p_k(\cdot;\theta_{k+1})\bigr)
=a\bigl(e_k(\cdot;\Theta_k),p_k(\cdot;\theta_{k+1})\bigr)$, and hence
\begin{align}
  &a\bigl(e_{k+1}(\cdot;\Theta_{k+1}),p_k(\cdot;\theta_{k+1})\bigr) \notag\\
  &\qquad=R_k\bigl(p_k(\cdot;\theta_{k+1})\bigr)
     -\alpha_k a\bigl(p_k(\cdot;\theta_{k+1}),p_k(\cdot;\theta_{k+1})\bigr)=0.
  \label{eq:error-direction-orthogonality}
\end{align}
Thus, the update removes the component of the current error along the chosen direction.
{These properties follow from this choice of step size and are independent of the particular neural network-based method.}

For the {OI-SD} direction defined by~\eqref{eq:auxiliary-problem}, let
\begin{equation}
  \gamma_k=
    \frac{\lVert q_k(\cdot)-p_k(\cdot;\theta_{k+1})\rVert_a}
         {\lVert q_k(\cdot)\rVert_a},
  \qquad R_k\neq0.
  \label{eq:relative-direction-defect}
\end{equation}
This quantity measures the relative error of the computed direction with respect to the ideal
auxiliary solution.

\begin{proposition}
  \label{prop:conditional-error-reduction}
  Under the assumptions of Theorem~\ref{thm:one-step-error-decrease}, with
  $q_k$ defined by~\eqref{eq:auxiliary-problem} and $\gamma_k$ by~\eqref{eq:relative-direction-defect},
  one {OI-SD} update satisfies
  \begin{equation}
    \lVert e_{k+1}(\cdot;\Theta_{k+1})\rVert_a
    \leq\min\{1,\gamma_k\}\lVert e_k(\cdot;\Theta_k)\rVert_a.
    \label{eq:conditional-error-reduction}
  \end{equation}
  In particular, $0\leq\gamma_k<1$ gives an explicit one-step reduction factor for the error.
\end{proposition}

\begin{proof}
  The weak equation for $u^\star$, the definition of $R_k$, and
  \eqref{eq:auxiliary-problem} give
  \begin{equation}
    a\bigl(q_k(\cdot)-e_k(\cdot;\Theta_k),v\bigr)=0,
    \qquad v\in H_0^1(\Omega).
  \end{equation}
  Coercivity therefore implies $q_k(\bm x)=e_k(\bm x;\Theta_k)$. By the line minimization
  and~\eqref{eq:energy-functional-error-relation},
  \begin{align*}
    \lVert e_{k+1}(\cdot;\Theta_{k+1})\rVert_a
    &=\min_{\alpha\in\R}
        \lVert e_k(\cdot;\Theta_k)-\alpha p_k(\cdot;\theta_{k+1})\rVert_a
     \leq\lVert e_k(\cdot;\Theta_k)\rVert_a,\\
    \lVert e_{k+1}(\cdot;\Theta_{k+1})\rVert_a
    &\leq\lVert e_k(\cdot;\Theta_k)-p_k(\cdot;\theta_{k+1})\rVert_a.
  \end{align*}
  The two bounds follow by taking $\alpha=0$ and $\alpha=1$, respectively. Substituting
  $q_k=e_k$ into~\eqref{eq:relative-direction-defect} proves the estimate.
\end{proof}

Proposition~\ref{prop:conditional-error-reduction} quantifies how the accuracy of solving the auxiliary problem controls 
an upper bound on the error after one update. When $\gamma_k<1$, it supplies a quantitative
reduction factor. For $\gamma_k\geq1$, the bound is nonexpansive; strict decrease still follows
from the nonzero residual pairing in Theorem~\ref{thm:one-step-error-decrease}.

\begin{corollary}
  \label{cor:exact-direction-one-step}
  Under the assumptions of Proposition~\ref{prop:conditional-error-reduction}, if $\gamma_k=0$,
  then $\alpha_k=1$ and
  $u_{k+1}(\bm x;\Theta_{k+1})=u^\star(\bm x)$.
\end{corollary}

\begin{proof}
  The estimate~\eqref{eq:conditional-error-reduction} gives
  $\lVert e_{k+1}(\cdot;\Theta_{k+1})\rVert_a=0$. Moreover, $\gamma_k=0$ implies
  $p_k(\cdot;\theta_{k+1})=q_k(\cdot)$, and~\eqref{eq:auxiliary-problem} yields
  \begin{equation}
    R_k\bigl(p_k(\cdot;\theta_{k+1})\bigr)
    =a\bigl(p_k(\cdot;\theta_{k+1}),p_k(\cdot;\theta_{k+1})\bigr).
    \label{eq:exact-direction-step-size}
  \end{equation}
  Equation~\eqref{eq:step-size} consequently gives $\alpha_k=1$.
\end{proof}

{The preceding statements concern exact bilinear forms.}
For a nonlinear problem, the same statements apply separately to each symmetric, coercive
subproblem generated by Picard linearization.
\section{Numerical experiments}
\label{sec:numerical-experiments}

\subsection{Experimental setup}
\label{sec:experimental-settings}

We evaluate OI-SD on one- and two-dimensional linear and nonlinear elliptic problems.
All computations are performed in 64-bit floating-point arithmetic with the random seed fixed at $1$.
{We use PINN~\citep{raissi2019pinn}, DGM~\citep{sirignano2018dgm}, DRM~\citep{e2018deepritz}, and SNN~\citep{xu2025snn} to solve the auxiliary problem.}
For the first auxiliary problem, we use a standard multilayer perceptron (MLP) with the
hyperbolic tangent ($\tanh$) activation function~\citep{xu2025snn}.
For subsequent auxiliary problems, we adopt a ResNet architecture with the sine activation function
to better represent high-frequency components in solutions.

For each subproblem, we first train the
neural network for $60000$ full-batch iterations using Adam. The learning rate starts at $10^{-3}$
and is multiplied by $0.93$ every $1000$ iterations. The Adam parameters are $\beta_1=0.9$,
$\beta_2=0.999$, and $\varepsilon_{\mathrm{Adam}}=10^{-8}$. We then apply at most $20000$
L-BFGS iterations with a history size of $30$ and a convergence tolerance of $10^{-6}$.
Each L-BFGS iteration allows at most $20$ line-search steps. Optimization terminates when
the gradient norm is no greater than $10^{-6}$ or the maximum number of iterations is reached.
The training loss combines the mean squared PDE residual and the mean squared boundary error
with respective weights of $1$ and $10$.

For the OI-SD iteration, we set the relative-increment tolerance to
$\varepsilon_{\mathrm{lin}}=10^{-14}$ and the maximum number of iterations to $K_{\max}=10$.
For nonlinear problems, the outer nonlinear iteration uses
$\varepsilon_{\mathrm{nl}}=10^{-14}$ and $S_{\max}=100$.

Before solving the SNN least-squares problem, we scale each row of the coefficient matrix so that
its largest entry in absolute value is $1$. The corresponding right-hand-side entry is scaled by
the same factor. The test points are independent of the training points in every example.

Let $u^{\mathrm{NN}}$ and $u_{\mathrm{exact}}$ denote the numerical and exact solutions, respectively. For OI-SD,
$u^{\mathrm{NN}}$ is the final iterate returned by Algorithm~\ref{alg:nss-sd} for a linear problem or
Algorithm~\ref{alg:nonlinear-nss-sd} for a nonlinear problem. We measure the numerical error using the relative $L^2$ error and the $L^\infty$ error:
\begin{equation}
  \begin{aligned}
    E_{L^2}
    &=\frac{\lVert u^{\mathrm{NN}}-u_{\mathrm{exact}}\rVert_{L^2(\Omega)}}
            {\lVert u_{\mathrm{exact}}\rVert_{L^2(\Omega)}},
    \qquad
    E_\infty
    =\lVert u^{\mathrm{NN}}-u_{\mathrm{exact}}\rVert_{L^\infty(\Omega)}.
  \end{aligned}
  \label{eq:numerical-errors}
\end{equation}
For the energy comparisons, we report the energy difference
$\Delta J=J(u^{\mathrm{NN}})-J(u_{\mathrm{exact}})$.

\FloatBarrier
\subsection{One-dimensional Poisson equation}
\label{sec:experiment-poisson-1d}

We first consider the boundary value problem on $\Omega=(0,8)$,
\begin{equation}
  \begin{cases}
    -u''(x)=f(x), & x\in(0,8),\\
    u(0)=u(8)=g,
  \end{cases}
  \label{eq:experiment-poisson-1d}
\end{equation}
where $g=2+\sin(3\pi/20)\cos(\pi/10)$. The exact solution is
\begin{equation}
  u_{\mathrm{exact}}(x)
    =\sin\!\left(3\pi x+\frac{3\pi}{20}\right)
      \cos\!\left(2\pi x+\frac{\pi}{10}\right)+2.
  \label{eq:experiment-poisson-1d-solution}
\end{equation}
The right-hand side $f$ is computed from the exact solution.
The energy of the exact solution is $J(u_{\mathrm{exact}})=-13\pi^2$.
The boundary conditions are homogenized before applying OI-SD.

We use $1000$ uniformly spaced training points on $[0,8]$.
{The integrals used to compute the step size, energy, and error are evaluated
by composite Gauss--Legendre quadrature.} We partition $[0,8]$ into $256$ equal subintervals
and apply a four-point rule on each subinterval. This gives $1024$ quadrature points in total.
Numerical errors are evaluated on a refined uniform grid independent of both the training
and quadrature points.

Table~\ref{tab:poisson-1d-results} compares the final results of the different methods.
Here $\mathfrak S$ is the neural network-based   method to solve the auxiliary problem, $N_{\mathrm{it}}$ denotes the number of OI-SD iterations.
We use a zero initial approximation. The initial approximation is not counted as an iteration.
{The relative $L^2$ errors of the standalone PINN, DGM, DRM, and SNN  are of order
$10^{-4}$, $10^{-5}$, $10^{-3}$, and $10^{-8}$, respectively.} {OI-SD reduces these errors to
$1.37\times10^{-15}$, $4.12\times10^{-16}$, $3.18\times10^{-15}$, and $1.86\times10^{-16}$,
after $5$, $5$, $6$, and $3$ iterations, respectively.} {All four values are at the level of machine precision.}
The energy differences also decrease substantially as the solution accuracy improves.

\begin{table}[!htbp]
  \centering
  \caption{Comparison of methods for the one-dimensional Poisson equation.}
  \label{tab:poisson-1d-results}
  \small
  \setlength{\tabcolsep}{2pt}
  \renewcommand{\arraystretch}{1.15}
  \begin{tabular}{cccccc}
    \toprule
    Method & $\mathfrak S$ & $E_{L^2}$ & $E_\infty$ & $\Delta J$ & $N_{\mathrm{it}}$ \\
    \midrule
    PINN & -- & $4.92\times10^{-4}$ & $3.15\times10^{-3}$ & $2.12\times10^{-3}$ & -- \\
    {{DGM}} & {{--}} & {$8.29\times10^{-5}$} & {$6.54\times10^{-4}$} & {$4.95\times10^{-4}$} & {{--}} \\
    {{DRM}} & {{--}} & {$2.51\times10^{-3}$} & {$7.76\times10^{-3}$} & {$8.92\times10^{-3}$} & {{--}} \\
    SNN & -- & $5.16\times10^{-8}$ & $2.84\times10^{-7}$ & $3.53\times10^{-11}$ & -- \\
    \midrule
    \multirow{4}{*}{OI-SD} & PINN & $1.37\times10^{-15}$ & $7.49\times10^{-15}$ & $3.86\times10^{-26}$ & $5$ \\
     & {{DGM}} & {$4.12\times10^{-16}$} & {$2.59\times10^{-15}$} & {$5.96\times10^{-27}$} & {$5$} \\
     & {{DRM}} & {$3.18\times10^{-15}$} & {$9.84\times10^{-15}$} & {$4.34\times10^{-26}$} & {$6$} \\
     & SNN & $1.86\times10^{-16}$ & $1.10\times10^{-15}$ & $7.27\times10^{-28}$ & $3$ \\
    \bottomrule
  \end{tabular}
\end{table}

\begin{figure}[!htbp]
  \centering
  \begin{subfigure}[t]{0.41\textwidth}
    \centering
    \includegraphics[width=\linewidth]{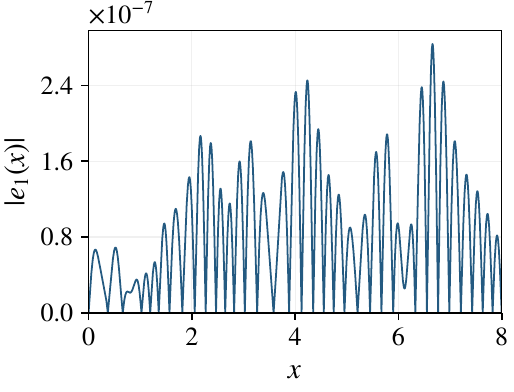}
    \caption{$\lvert e_1(\bm x;\Theta_1)\rvert$}
  \end{subfigure}\hspace{0.04\textwidth}
  \begin{subfigure}[t]{0.41\textwidth}
    \centering
    \includegraphics[width=\linewidth]{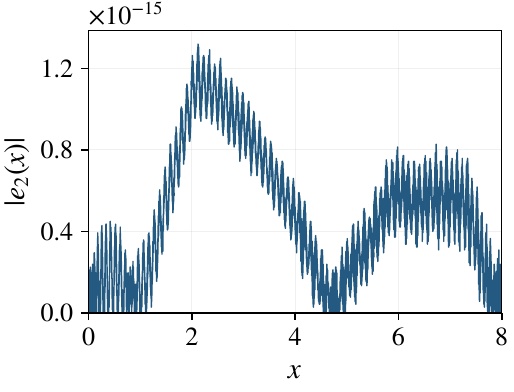}
    \caption{$\lvert e_2(\bm x;\Theta_2)\rvert$}
  \end{subfigure}
  \caption{Absolute errors after the first two OI-SD iterations using SNN for the one-dimensional Poisson equation.}
  \label{fig:poisson-1d-errors}
\end{figure}

\begin{figure}[!htbp]
  \centering
  \includegraphics[width=0.45\linewidth]{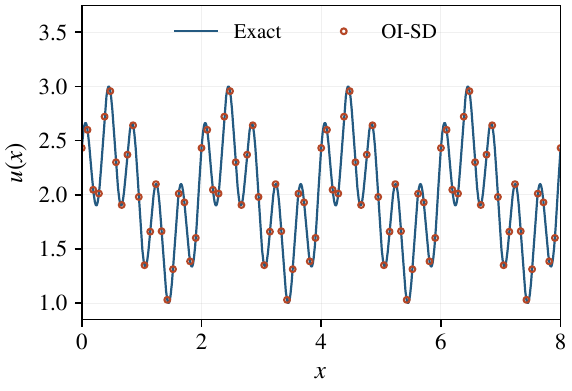}
  \caption{Final OI-SD solution using SNN and the exact solution for the one-dimensional Poisson equation.}
  \label{fig:poisson-1d-solution}
\end{figure}

Table~\ref{tab:poisson-1d-history} reports the relative $L^2$ errors at successive OI-SD iterations.
OI-SD achieves accuracy close to machine precision within a few iterations with four methods.
{With PINN, DGM, and DRM, the error decreases by approximately 3--4 orders of magnitude per iteration
before reaching the machine-precision level.}
The higher accuracy of SNN in solving the auxiliary problem reduces the number of iterations required.
In fact, OI-SD using SNN attains machine precision by the second iteration.
Figure~\ref{fig:poisson-1d-errors} shows the absolute error distributions after the first two
OI-SD iterations using SNN. Figure~\ref{fig:poisson-1d-solution} compares the final
OI-SD solution with the exact solution.
For the remaining numerical experiments, we use SNN to solve the auxiliary problem for OI-SD.

\begin{table}[!htbp]
  \centering
  \caption{Relative $L^2$ errors at successive OI-SD iterations for the one-dimensional Poisson equation.}
  \label{tab:poisson-1d-history}
  \small
  \setlength{\tabcolsep}{2pt}
  \renewcommand{\arraystretch}{1.15}
  \resizebox{\linewidth}{!}{%
  \begin{tabular}{ccccccc}
    \toprule
    $\mathfrak S$ & {$k=1$} & {$k=2$} & {$k=3$} & {$k=4$} & {$k=5$} & {$k=6$} \\
    \midrule
    {PINN} & {$4.92\times10^{-4}$} & {$5.26\times10^{-8}$} & {$2.83\times10^{-12}$} & {$2.08\times10^{-15}$} & {$1.37\times10^{-15}$} & {--} \\
    {{DGM}} & {$8.29\times10^{-5}$} & {$8.52\times10^{-9}$} & {$5.42\times10^{-13}$} & {$6.37\times10^{-16}$} & {$4.12\times10^{-16}$} & {--} \\
    {{DRM}} & {$2.51\times10^{-3}$} & {$5.10\times10^{-6}$} & {$7.30\times10^{-9}$} & {$3.85\times10^{-12}$} & {$4.19\times10^{-15}$} & {$3.18\times10^{-15}$} \\
    {SNN} & {$5.16\times10^{-8}$} & {$2.86\times10^{-16}$} & {$1.86\times10^{-16}$} & {--} & {--} & {--} \\
    \bottomrule
  \end{tabular}%
  }
\end{table}

To examine whether OI-SD can achieve high accuracy starting with a small number of training points,
we progressively increase the sampling resolution over successive iterations. The first four iterations
use $80$, $160$, $320$, and $640$ uniformly spaced training points, respectively.
As shown in Table~\ref{tab:poisson-1d-refinement},
the relative $L^2$ error decreases from order $10^{-5}$ to order $10^{-15}$. These results show that
high accuracy can be attained with progressively refined training sets, without requiring dense sampling
from the first iteration.

\begin{table}[!htbp]
  \centering
  \caption{OI-SD iteration history with increasing numbers of training points for the one-dimensional Poisson equation.}
  \label{tab:poisson-1d-refinement}
  \small
  \setlength{\tabcolsep}{5pt}
  \renewcommand{\arraystretch}{1.15}
  \begin{tabular}{ccccc}
    \toprule
     Iteration index & Training points & $E_{L^2}$ & $E_\infty$ & $\Delta J$ \\
    \midrule
    $1$ & $80$ & $4.89\times10^{-5}$ & $2.72\times10^{-4}$ & $2.41\times10^{-5}$ \\
    $2$ & $160$ & $3.36\times10^{-9}$ & $1.72\times10^{-8}$ & $1.62\times10^{-13}$ \\
    $3$ & $320$ & $7.51\times10^{-15}$ & $3.38\times10^{-14}$ & $1.11\times10^{-24}$ \\
    $4$ & $640$ & $3.12\times10^{-15}$ & $1.83\times10^{-14}$ & $1.96\times10^{-25}$ \\
    \bottomrule
  \end{tabular}
\end{table}

We further examine whether OI-SD can achieve high accuracy by starting with a narrow network
and increasing its width over successive iterations. The networks constructed in the first four
iterations have $10$, $20$, $50$, and $500$ neurons per hidden layer, respectively. The number of
training points is fixed at $1000$.
Table~\ref{tab:poisson-1d-width-history} shows that the errors decrease throughout the iteration
and reach the level of machine precision at the fourth iteration. This demonstrates that a wide network
is not required from the outset; high accuracy can also be attained by progressively increasing
the network width.

\begin{table}[!htbp]
  \centering
  \caption{OI-SD iteration history with increasing network width for the one-dimensional Poisson equation.}
  \label{tab:poisson-1d-width-history}
  \small
  \renewcommand{\arraystretch}{1.15}
  \begin{tabular}{ccccc}
    \toprule
     Iteration index & \begin{tabular}[c]{@{}c@{}}Neurons per\\hidden layer\end{tabular} & $E_{L^2}$ & $E_\infty$ & $\Delta J$ \\
    \midrule
    $1$ & $10$ & $3.18\times10^{-3}$ & $1.96\times10^{-2}$ & $7.86\times10^{-2}$ \\
    $2$ & $20$ & $5.72\times10^{-6}$ & $3.04\times10^{-5}$ & $3.63\times10^{-7}$ \\
    $3$ & $50$ & $5.43\times10^{-10}$ & $2.74\times10^{-9}$ & $4.47\times10^{-15}$ \\
    $4$ & $500$ & $3.91\times10^{-16}$ & $1.88\times10^{-15}$ & $3.21\times10^{-27}$ \\
    \bottomrule
  \end{tabular}
\end{table}

These numerical results demonstrate the accuracy and effectiveness of OI-SD for one-dimensional problems.

\subsection{Two-dimensional Poisson equation}
\label{sec:experiment-poisson-2d}

We next consider the Poisson equation on the unit square $\Omega=(0,1)^2$,
\begin{equation}
  \begin{cases}
    -\Delta u=f, & \bm x\in\Omega,\\
    u=0, & \bm x\in\partial\Omega.
  \end{cases}
  \label{eq:experiment-poisson-2d}
\end{equation}
The exact solution and the corresponding right-hand side are
\begin{equation}
  u_{\mathrm{exact}}(x,y)=\sin(\pi x)\sin(\pi y),
  \qquad
  f(x,y)=2\pi^2\sin(\pi x)\sin(\pi y).
  \label{eq:experiment-poisson-2d-solution}
\end{equation}

Unless otherwise stated, all two-dimensional experiments from this point onward use $256$ uniformly
spaced training points in each coordinate direction. The resulting tensor-product grid contains $256\times256=65536$ training points. {We evaluate the integrals in the step-size formula using a composite four-point
Gauss--Legendre rule on $256$ subintervals in each coordinate direction.}
This gives $1024\times1024$ tensor-product quadrature points. Errors are evaluated on an independent
$300\times300$ uniform test grid. Examples~3--8 use the same setting.

\begin{figure}[!htbp]
  \centering
  \begin{subfigure}[t]{0.42\textwidth}
    \centering
    \includegraphics[width=\linewidth]{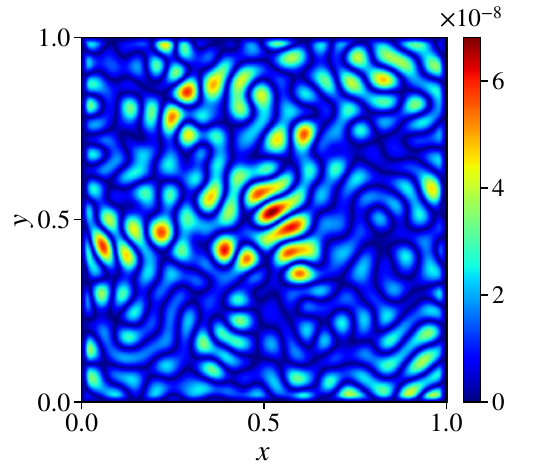}
    \caption{$\lvert e_1(\bm x;\Theta_1)\rvert$}
  \end{subfigure}\hspace{0.04\textwidth}
  \begin{subfigure}[t]{0.42\textwidth}
    \centering
    \includegraphics[width=\linewidth]{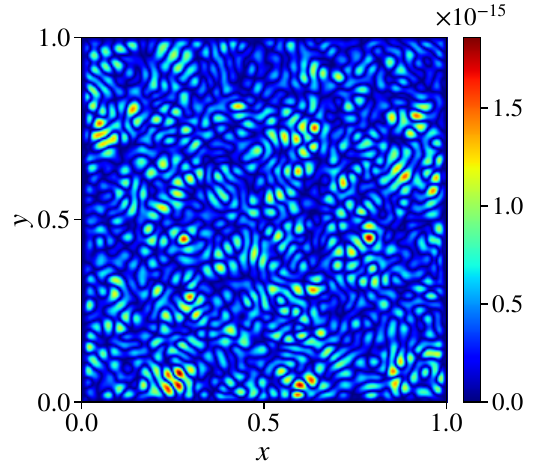}
    \caption{$\lvert e_2(\bm x;\Theta_2)\rvert$}
  \end{subfigure}
  
  \caption{Absolute errors after the first two OI-SD iterations using SNN for the two-dimensional Poisson equation.}
  \label{fig:poisson-2d-results}
\end{figure}

\begin{figure}[!htbp]
  \centering
  \includegraphics[width=0.50\linewidth]{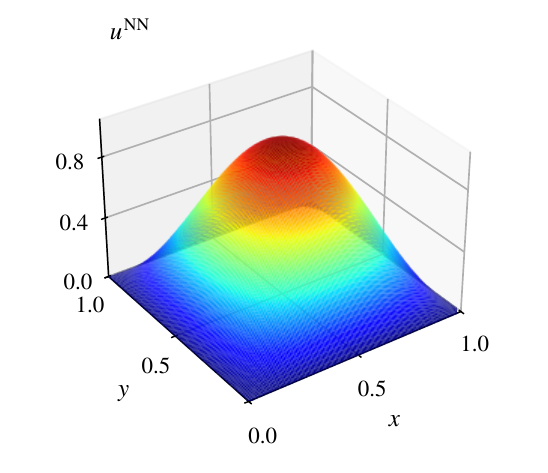}
  \caption{Final OI-SD solution using SNN for the two-dimensional Poisson equation.}
  \label{fig:poisson-2d-solution}
\end{figure}

Table~\ref{tab:poisson-2d-results} compares the results of the different methods.
{The standalone PINN, DGM, DRM, and SNN  yield relative $L^2$ errors of order $10^{-4}$, $10^{-5}$, $10^{-3}$, and $10^{-8}$,
respectively.} OI-SD reduces the relative $L^2$ error of the SNN approximation to
$7.79\times10^{-16}$. This error is at the level of machine precision.
Figure~\ref{fig:poisson-2d-results} shows the absolute error distributions after the first two
iterations. Figure~\ref{fig:poisson-2d-solution} shows the final OI-SD solution.

\begin{table}[!htbp]
  \centering
  \caption{Comparison of methods for the two-dimensional Poisson equation.}
  \label{tab:poisson-2d-results}
  \small
  \renewcommand{\arraystretch}{1.15}
  \begin{tabular}{cccc}
    \toprule
    Method & $E_{L^2}$ & $E_\infty$ & $N_{\mathrm{it}}$ \\
    \midrule
    PINN & $6.14\times10^{-4}$ & $1.80\times10^{-3}$ & -- \\
    {{DGM}} & {$7.35\times10^{-5}$} & {$3.54\times10^{-4}$} & {{--}} \\
    {{DRM}} & {$1.43\times10^{-3}$} & {$2.90\times10^{-3}$} & {{--}} \\
    SNN & $3.37\times10^{-8}$ & $1.44\times10^{-7}$ & -- \\
    OI-SD (present) & $7.79\times10^{-16}$ & $1.13\times10^{-15}$ & $3$ \\
    \bottomrule
  \end{tabular}
\end{table}

We next refine the training grid over successive OI-SD iterations.
The first three iterations use uniform grids of $16\times16$, $64\times64$, and
$256\times256$ training points, respectively.
All other training and quadrature settings remain unchanged.
Table~\ref{tab:poisson-2d-refinement} reports the resulting iteration history.
The errors decrease as the grid is refined and reach machine precision at the third iteration.

\begin{table}[!htbp]
  \centering
  \caption{OI-SD iteration history with progressively refined training grids for the two-dimensional Poisson equation.}
  \label{tab:poisson-2d-refinement}
  \small
  \renewcommand{\arraystretch}{1.15}
  \begin{tabular}{cccc}
    \toprule
    Iteration index & Training grid & $E_{L^2}$ & $E_\infty$ \\
    \midrule
    $1$ & $16\times16$   & $6.83\times10^{-5}$ & $1.36\times10^{-4}$ \\
    $2$ & $64\times64$   & $8.44\times10^{-10}$ & $3.30\times10^{-9}$ \\
    $3$ & $256\times256$ & $6.77\times10^{-16}$ & $8.26\times10^{-16}$ \\
    \bottomrule
  \end{tabular}
\end{table}

These numerical results demonstrate the accuracy and effectiveness of OI-SD for
two-dimensional problems.

\subsection{Reaction--diffusion equation}
\label{sec:experiment-reaction-diffusion}

We consider the following reaction--diffusion problem
\begin{equation}
  \begin{cases}
    -\Delta u+u=f, & \bm x\in\Omega,\\
    u=0, & \bm x\in\partial\Omega.
  \end{cases}
  \label{eq:experiment-reaction-diffusion}
\end{equation}
We choose the asymmetric polynomial exact solution
\begin{equation}
  u_{\mathrm{exact}}(x,y)=32x^2(1-x)y(1-y)^2.
  \label{eq:experiment-reaction-diffusion-solution}
\end{equation}
Let $a(x)=x^2(1-x)$ and $b(y)=y(1-y)^2$. The corresponding manufactured source term is
\begin{equation}
  f(x,y)
  =32\left[(6x-2)b(y)+(4-6y)a(x)+a(x)b(y)\right].
  \label{eq:experiment-reaction-diffusion-source}
\end{equation}

\begin{figure}[!htbp]
  \centering
  \begin{subfigure}[t]{0.45\textwidth}
    \centering
    \includegraphics[width=\linewidth]{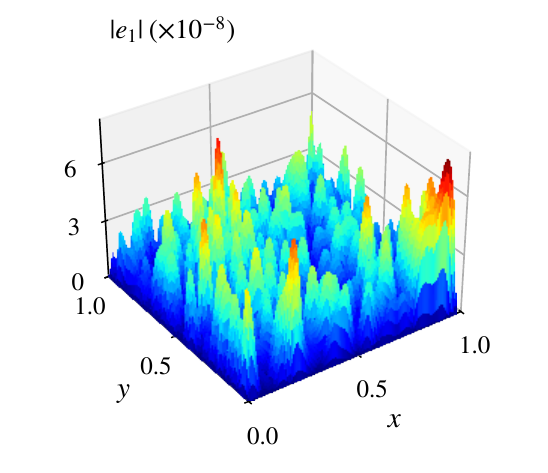}
    \caption{$\lvert e_1(\bm x;\Theta_1)\rvert$}
  \end{subfigure}\hfill
  \begin{subfigure}[t]{0.45\textwidth}
    \centering
    \includegraphics[width=\linewidth]{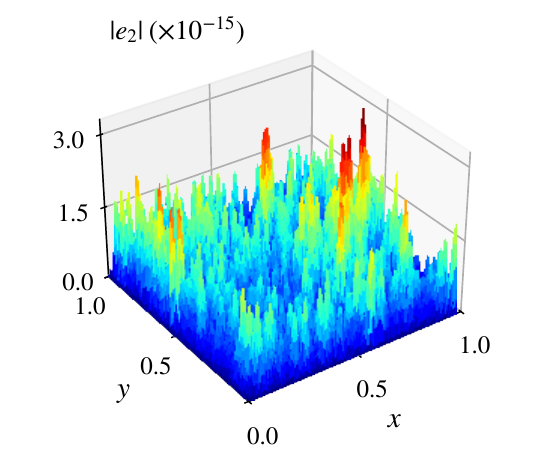}
    \caption{$\lvert e_2(\bm x;\Theta_2)\rvert$}
  \end{subfigure}
  \caption{Absolute errors after the first and second OI-SD iterations using SNN for the reaction--diffusion equation.}
  \label{fig:reaction-diffusion-results}
\end{figure}

Table~\ref{tab:reaction-diffusion-results} compares the numerical errors for this problem.
{The relative $L^2$ errors are of order $10^{-3}$ for PINN, $10^{-4}$ for DGM, $10^{-3}$ for DRM, and $10^{-8}$ for SNN.}
OI-SD reduces both the relative $L^2$ error and the $L^\infty$ error to order $10^{-15}$.
The method thus retains high accuracy for an elliptic problem with a reaction term and an
asymmetric solution. Figure~\ref{fig:reaction-diffusion-results} presents the absolute error
distributions after the first two iterations.

\begin{table}[!htbp]
  \centering
  \caption{Comparison of methods for the reaction--diffusion equation.}
  \label{tab:reaction-diffusion-results}
  \small
  \renewcommand{\arraystretch}{1.15}
  \begin{tabular}{cccc}
    \toprule
    Method & $E_{L^2}$ & $E_\infty$ & $N_{\mathrm{it}}$ \\
    \midrule
    PINN & $2.38\times10^{-3}$ & $1.03\times10^{-2}$ & -- \\
    {{DGM}} & {$9.24\times10^{-4}$} & {$4.28\times10^{-3}$} & {{--}} \\
    {{DRM}} & {$4.13\times10^{-3}$} & {$3.99\times10^{-2}$} & {{--}} \\
    SNN & $6.24\times10^{-8}$ & $2.47\times10^{-7}$ & -- \\
    OI-SD (present) & $1.91\times10^{-15}$ & $2.79\times10^{-15}$ & $3$ \\
    \bottomrule
  \end{tabular}
\end{table}

\FloatBarrier
\subsection{Anisotropic diffusion equation}
\label{sec:experiment-anisotropic-diffusion}

We consider the variable-coefficient diffusion problem
\begin{equation}
  \begin{cases}
    -\nabla\cdot\bigl(\mathbf D(x,y)\nabla u\bigr)=f,
      & \bm x\in\Omega,\\
    u=0, & \bm x\in\partial\Omega.
  \end{cases}
  \label{eq:experiment-anisotropic-diffusion}
\end{equation}
Let
\begin{equation}
  R_\chi=
  \begin{pmatrix}
    \cos\chi & -\sin\chi\\
    \sin\chi & \cos\chi
  \end{pmatrix},
  \qquad \chi=\frac{\pi}{6},
  \label{eq:experiment-rotation-matrix}
\end{equation}
and set
\begin{equation}
  \mathbf D(x,y)=R_\chi
  \begin{pmatrix}
    a_1(x,y)&0\\
    0&a_2(x,y)
  \end{pmatrix}
  R_\chi^{\mathsf T},
  \label{eq:experiment-anisotropic-tensor}
\end{equation}
where
\begin{equation}
  a_1(x,y)=1+\frac12\sin(\pi x)\sin(\pi y),
  \qquad
  a_2(x,y)=2+\frac12\cos(\pi x)\cos(\pi y).
  \label{eq:experiment-anisotropic-eigenvalues}
\end{equation}
The matrix $\mathbf D(x,y)$ is symmetric.
We take the exact solution to be
\begin{equation}
  u_{\mathrm{exact}}(x,y)=4x(1-x)\sin(\pi y),
  \label{eq:experiment-anisotropic-solution}
\end{equation}
and obtain the corresponding right-hand side as
\begin{equation}
  f(x,y)
  =-\nabla\cdot\left(
    \mathbf D(x,y)\nabla\left[4x(1-x)\sin(\pi y)\right]
  \right).
  \label{eq:experiment-anisotropic-source}
\end{equation}

\begin{figure}[!htbp]
  \centering
  \begin{subfigure}[t]{0.43\textwidth}
    \centering
    \includegraphics[width=\linewidth]{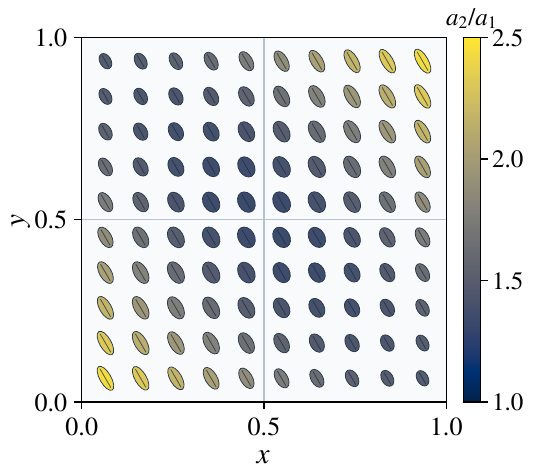}
    \caption{Diffusion tensor $\mathbf D(x,y)$}
  \end{subfigure}\hspace{0.04\textwidth}
  \begin{subfigure}[t]{0.43\textwidth}
    \centering
    \includegraphics[width=\linewidth]{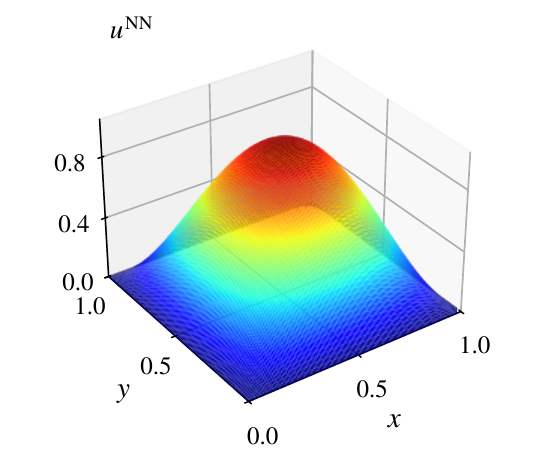}
    \caption{OI-SD}
  \end{subfigure}

  \smallskip
  \begin{subfigure}[t]{0.43\textwidth}
    \centering
    \includegraphics[width=\linewidth]{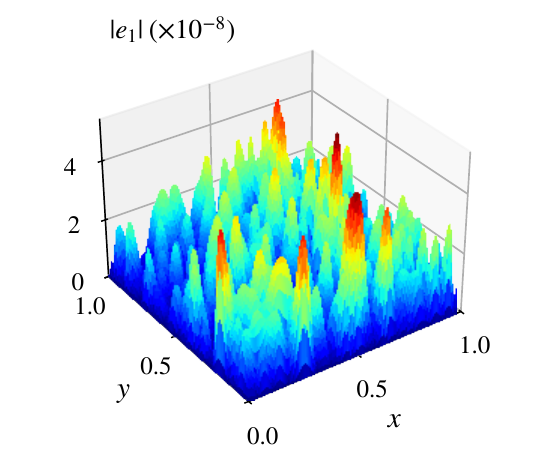}
    \caption{$\lvert e_1(\bm x;\Theta_1)\rvert$}
  \end{subfigure}\hspace{0.04\textwidth}
  \begin{subfigure}[t]{0.43\textwidth}
    \centering
    \includegraphics[width=\linewidth]{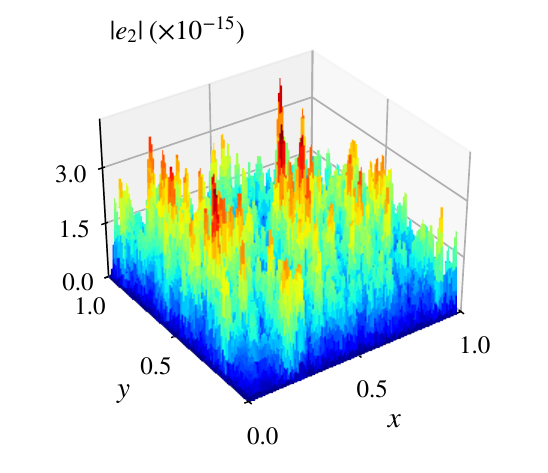}
    \caption{$\lvert e_2(\bm x;\Theta_2)\rvert$}
  \end{subfigure}
  \caption{Anisotropic diffusion problem: (a) Diffusion tensor. The ellipse axes align with the eigenvectors and the semiaxis sizes are proportional to the eigenvalues. Color indicates $a_2/a_1$. (b) OI-SD solution. (c,d) Absolute errors after the first two OI-SD iterations using SNN.}
  \label{fig:anisotropic-diffusion-results}
\end{figure}

Table~\ref{tab:anisotropic-diffusion-results} compares the numerical errors of PINN, {DGM, DRM,} SNN,
and OI-SD for the anisotropic diffusion problem. OI-SD reduces the relative $L^2$
error of the SNN approximation from $2.47\times10^{-8}$ to $1.83\times10^{-15}$.
The $L^\infty$ error also reaches order $10^{-15}$.
These results show that OI-SD substantially improves the accuracy of the neural approximation.
Figure~\ref{fig:anisotropic-diffusion-results} shows an ellipse representation of the diffusion tensor,
the final OI-SD solution, and the absolute error distributions after the first two iterations.

\begin{table}[!htbp]
  \centering
  \caption{Comparison of methods for the anisotropic diffusion equation.}
  \label{tab:anisotropic-diffusion-results}
  \small
  \renewcommand{\arraystretch}{1.15}
  \begin{tabular}{cccc}
    \toprule
    Method & $E_{L^2}$ & $E_\infty$ & $N_{\mathrm{it}}$ \\
    \midrule
    PINN & $9.62\times10^{-4}$ & $2.34\times10^{-3}$ & -- \\
    {{DGM}} & {$5.81\times10^{-4}$} & {$1.92\times10^{-3}$} & {{--}} \\
    {{DRM}} & {$5.26\times10^{-3}$} & {$1.31\times10^{-2}$} & {{--}} \\
    SNN & $2.47\times10^{-8}$ & $6.20\times10^{-8}$ & -- \\
    OI-SD (present) & $1.83\times10^{-15}$ & $3.76\times10^{-15}$ & $3$ \\
    \bottomrule
  \end{tabular}
\end{table}

These numerical results further demonstrate that OI-SD maintains high accuracy for
more general elliptic problems.

\FloatBarrier
\subsection{Semilinear elliptic equation with an exponential reaction term}
\label{sec:experiment-exponential-reaction}

We now consider the semilinear elliptic problem
\begin{equation}
  \begin{cases}
    -\Delta u+e^u-1=f, & \bm x\in\Omega,\\
    u=0, & \bm x\in\partial\Omega.
  \end{cases}
  \label{eq:experiment-exponential-reaction}
\end{equation}
The exact solution is chosen as
\begin{equation}
  u_{\mathrm{exact}}(x,y)
  =\frac12\sin(\pi x)\sin(2\pi y).
  \label{eq:experiment-exponential-solution}
\end{equation}
The corresponding right-hand side is
\begin{equation}
  f(x,y)=5\pi^2u_{\mathrm{exact}}(x,y)
         +e^{u_{\mathrm{exact}}(x,y)}-1.
  \label{eq:experiment-exponential-source}
\end{equation}
In the nonlinear iteration, we take $\mathcal L^{(s)}=-\Delta$ and $\mathcal N(u)=e^u-1$.
The linear operator $\mathcal L^{(s)}$ is symmetric positive definite.

\begin{figure}[!htbp]
  \centering
  \begin{subfigure}[t]{0.45\textwidth}
    \centering
    \includegraphics[width=\linewidth]{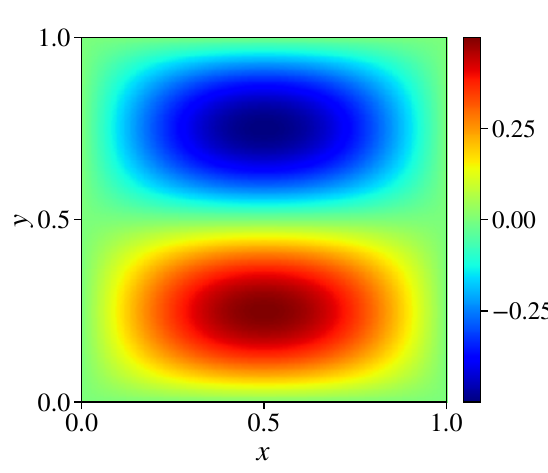}
    \caption{OI-SD}
  \end{subfigure}\hfill
  \begin{subfigure}[t]{0.45\textwidth}
    \centering
    \includegraphics[width=\linewidth]{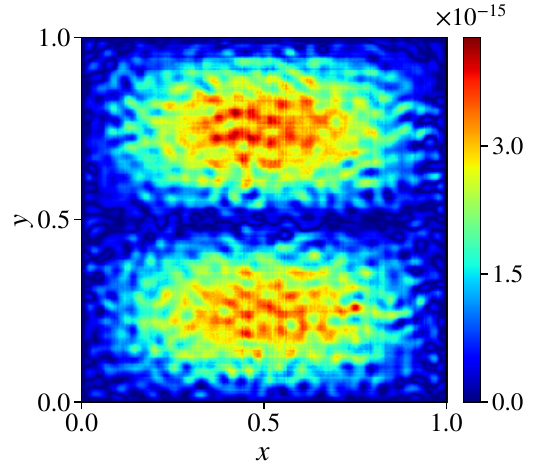}
    \caption{Final absolute error}
  \end{subfigure}
  \caption{Numerical solution and final absolute error obtained with OI-SD using SNN for the semilinear elliptic equation with an exponential reaction term.}
  \label{fig:exponential-reaction-results}
\end{figure}

\begin{figure}[!htbp]
  \centering
  \includegraphics[width=0.50\linewidth]{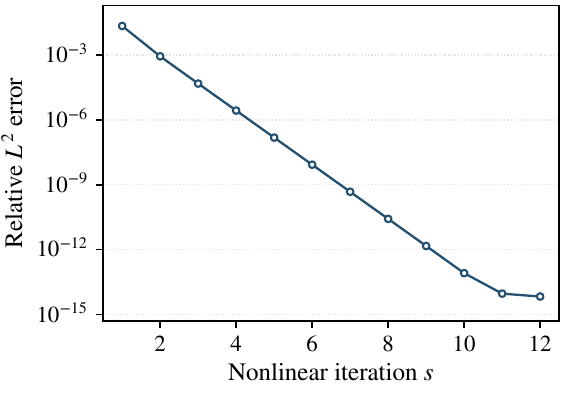}
  \caption{Relative $L^2$ error versus nonlinear iteration for the semilinear elliptic equation with an exponential reaction term.}
  \label{fig:exponential-reaction-history}
\end{figure}

Table~\ref{tab:exponential-reaction-results} compares the numerical errors of PINN, {DGM, DRM,} SNN,
and OI-SD. The notation $N_{\mathrm{nl}}$ denotes the number of nonlinear iterations
in this and the subsequent nonlinear examples. {PINN, DGM, DRM, and SNN yield relative $L^2$ errors of
$5.72\times10^{-4}$, $2.58\times10^{-4}$, $3.40\times10^{-3}$, and $2.76\times10^{-8}$, respectively.} The relative $L^2$ error of the SNN approximation drops to $6.87\times10^{-15}$
when OI-SD is applied to the linear subproblem at each nonlinear iteration. This error is at the level of machine precision.
Figure~\ref{fig:exponential-reaction-results} shows the OI-SD solution and the final absolute error distribution.
Figure~\ref{fig:exponential-reaction-history} shows how the relative $L^2$ error changes over the nonlinear iterations.

\begin{table}[!htbp]
  \centering
  \caption{Comparison of methods for the semilinear elliptic equation with an exponential reaction term.}
  \label{tab:exponential-reaction-results}
  \small
  \renewcommand{\arraystretch}{1.15}
  \begin{tabular}{cccc}
    \toprule
    Method & $E_{L^2}$ & $E_\infty$ & $N_{\mathrm{nl}}$ \\
    \midrule
    PINN & $5.72\times10^{-4}$ & $8.06\times10^{-4}$ & -- \\
    {{DGM}} & {$2.58\times10^{-4}$} & {$5.87\times10^{-4}$} & {{--}} \\
    {{DRM}} & {$3.40\times10^{-3}$} & {$5.62\times10^{-3}$} & {{--}} \\
    SNN & $2.76\times10^{-8}$ & $8.15\times10^{-8}$ & 6 \\
    OI-SD (present) & $6.87\times10^{-15}$ & $4.27\times10^{-15}$ & 12 \\
    \bottomrule
  \end{tabular}
\end{table}

These results demonstrate that OI-SD combined with nonlinear iteration also achieves
high accuracy for nonlinear problems.

\FloatBarrier
\subsection{Nonlinear Helmholtz equation}
\label{sec:experiment-nonlinear-helmholtz}

We next consider the nonlinear Helmholtz equation
\begin{equation}
  \begin{cases}
    -\Delta u-\kappa^2u+\beta\sin u=f, & \bm x\in\Omega,\\
    u=0, & \bm x\in\partial\Omega,
  \end{cases}
  \qquad \kappa=2,\quad\beta=1.
  \label{eq:experiment-nonlinear-helmholtz}
\end{equation}
Define
\begin{equation}
  S_{11}(x,y)=\sin(\pi x)\sin(\pi y),
  \qquad
  S_{22}(x,y)=\sin(2\pi x)\sin(2\pi y),
\end{equation}
and choose the two-mode exact solution
\begin{equation}
  u_{\mathrm{exact}}(x,y)=\frac12S_{11}(x,y)+\frac1{10}S_{22}(x,y).
  \label{eq:experiment-helmholtz-solution}
\end{equation}
The corresponding right-hand side is
\begin{equation}
  f(x,y)=\pi^2S_{11}(x,y)+\frac{4\pi^2}{5}S_{22}(x,y)
         -4u_{\mathrm{exact}}(x,y)+\sin\bigl(u_{\mathrm{exact}}(x,y)\bigr).
  \label{eq:experiment-helmholtz-source}
\end{equation}
The smallest eigenvalue of the Dirichlet Laplacian on the unit square is
$\lambda_1(-\Delta)=2\pi^2$. The choice $\kappa=2<\sqrt{2}\pi$ implies
that every nonzero $v\in H_0^1(\Omega)$ satisfies
\begin{equation}
  \int_\Omega\left(|\nabla v|^2-4v^2\right)\,\mathrm d\bm x
  \geq\left(1-\frac{4}{2\pi^2}\right)
       \lVert\nabla v\rVert_{L^2(\Omega)}^2>0.
  \label{eq:experiment-helmholtz-coercivity}
\end{equation}
In the nonlinear iteration, we take $\mathcal L^{(s)}=-\Delta-4I$ and $\mathcal N(u)=\sin u$.
Equation~\eqref{eq:experiment-helmholtz-coercivity} ensures that $\mathcal L^{(s)}$ is symmetric positive definite.

\begin{figure}[!htbp]
  \centering
  \begin{subfigure}[t]{0.45\textwidth}
    \centering
    \includegraphics[width=\linewidth]{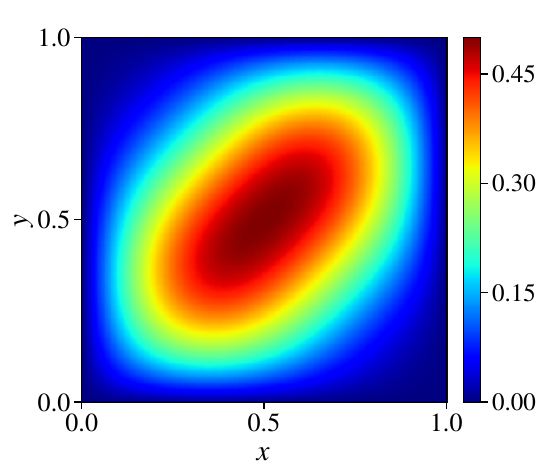}
    \caption{OI-SD}
  \end{subfigure}\hfill
  \begin{subfigure}[t]{0.45\textwidth}
    \centering
    \includegraphics[width=\linewidth]{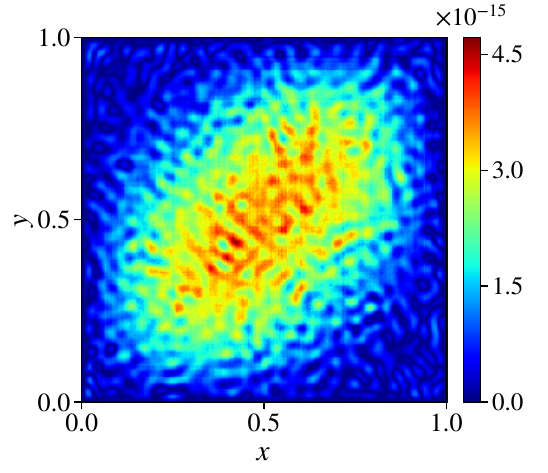}
    \caption{Final absolute error}
  \end{subfigure}
  \caption{Numerical solution and final absolute error obtained with OI-SD using SNN for the nonlinear Helmholtz equation.}
  \label{fig:nonlinear-helmholtz-results}
\end{figure}

\begin{figure}[!htbp]
  \centering
  \includegraphics[width=0.50\linewidth]{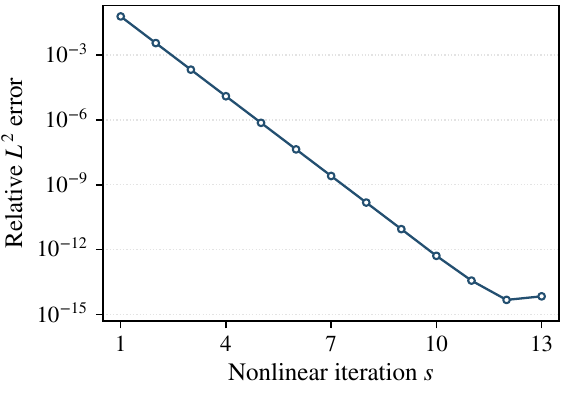}
  \caption{Relative $L^2$ error versus nonlinear iteration for the nonlinear Helmholtz equation.}
  \label{fig:nonlinear-helmholtz-history}
\end{figure}

Table~\ref{tab:nonlinear-helmholtz-results} compares the numerical errors of PINN, {DGM, DRM,} SNN,
and OI-SD. {PINN, DGM, DRM, and SNN yield relative $L^2$ errors of order $10^{-4}$, $10^{-4}$, $10^{-3}$, and $10^{-8}$,
respectively.} With OI-SD applied to the linear subproblems,
the relative $L^2$ error falls from $6.25\times10^{-8}$ for SNN alone to $7.01\times10^{-15}$.
Figure~\ref{fig:nonlinear-helmholtz-results} shows the OI-SD solution and the final
absolute error distribution. Figure~\ref{fig:nonlinear-helmholtz-history} shows how the
relative $L^2$ error changes over the nonlinear iterations.

\begin{table}[!htbp]
  \centering
  \caption{Comparison of methods for the nonlinear Helmholtz equation.}
  \label{tab:nonlinear-helmholtz-results}
  \small
  \renewcommand{\arraystretch}{1.15}
  \begin{tabular}{cccc}
    \toprule
    Method & $E_{L^2}$ & $E_\infty$ & $N_{\mathrm{nl}}$ \\
    \midrule
    PINN & $7.65\times10^{-4}$ & $9.43\times10^{-4}$ & -- \\
    {{DGM}} & {$5.54\times10^{-4}$} & {$9.36\times10^{-4}$} & {{--}} \\
    {{DRM}} & {$1.50\times10^{-3}$} & {$2.84\times10^{-3}$} & {{--}} \\
    SNN & $6.25\times10^{-8}$ & $2.88\times10^{-7}$ & 6 \\
    OI-SD (present) & $7.01\times10^{-15}$ & $4.72\times10^{-15}$ & 13 \\
    \bottomrule
  \end{tabular}
\end{table}

These results show that OI-SD retains high accuracy when the linearized operator
contains a negative reaction coefficient.

\FloatBarrier
\subsection{Stationary Allen--Cahn equation}
\label{sec:experiment-allen-cahn}

We consider the stationary Allen--Cahn equation
\begin{equation}
  \begin{cases}
    -\varepsilon^2\Delta u+u^3-u=f, & \bm x\in\Omega,\\
    u=0, & \bm x\in\partial\Omega,
  \end{cases}
  \qquad \varepsilon=\frac12.
  \label{eq:experiment-allen-cahn}
\end{equation}
Let $X=x(1-x)$ and $Y=y(1-y)$. The exact solution and the corresponding source term are
\begin{align}
  u_{\mathrm{exact}}(x,y)&=16XY,
  \label{eq:experiment-allen-cahn-solution}\\
  f(x,y)&=8(X+Y)+(16XY)^3-16XY.
  \label{eq:experiment-allen-cahn-source}
\end{align}
We take $\mathcal L^{(s)}=-\tfrac14\Delta-I$ and $\mathcal N(u)=u^3$.
The Poincar\'{e} inequality gives the following bound for every nonzero $v\in H_0^1(\Omega)$:
\begin{equation}
  \frac14\lVert\nabla v\rVert_{L^2(\Omega)}^2
  -\lVert v\rVert_{L^2(\Omega)}^2
  \geq\left(\frac14-\frac{1}{2\pi^2}\right)
       \lVert\nabla v\rVert_{L^2(\Omega)}^2>0.
  \label{eq:experiment-allen-cahn-coercivity}
\end{equation}
Equation~\eqref{eq:experiment-allen-cahn-coercivity} ensures that $\mathcal L^{(s)}$ is symmetric positive definite.

\begin{figure}[!htbp]
  \centering
  \begin{subfigure}[t]{0.43\textwidth}
    \centering
    \includegraphics[width=\linewidth]{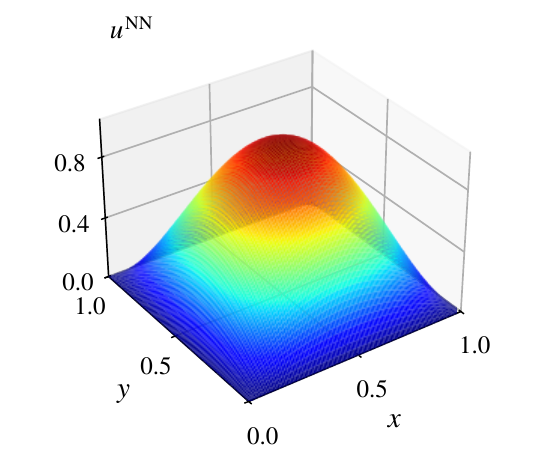}
    \caption{OI-SD}
  \end{subfigure}\hspace{0.04\textwidth}
  \begin{subfigure}[t]{0.43\textwidth}
    \centering
    \includegraphics[width=\linewidth]{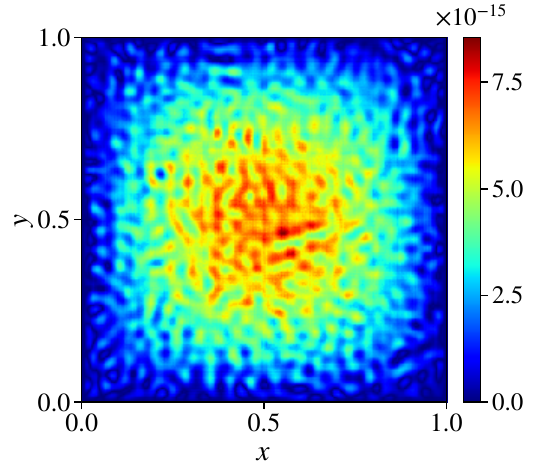}
    \caption{Final absolute error}
  \end{subfigure}
  \caption{Numerical solution and final absolute error obtained with OI-SD using SNN for the stationary Allen--Cahn equation.}
  \label{fig:allen-cahn-results}
\end{figure}

Table~\ref{tab:allen-cahn-results} compares the numerical errors of PINN, {DGM, DRM,} SNN, and OI-SD.
{PINN, DGM, DRM, and SNN yield relative $L^2$ errors of order $10^{-4}$, $10^{-4}$, $10^{-3}$, and $10^{-8}$, respectively.}
The relative $L^2$ error of the SNN approximation drops from $5.31\times10^{-8}$ to $6.67\times10^{-15}$
when OI-SD is applied to the linear subproblem at each nonlinear iteration.
The $L^\infty$ error reaches $8.55\times10^{-15}$.
Figure~\ref{fig:allen-cahn-results} shows the OI-SD solution and the final absolute error distribution.

\begin{table}[!htbp]
  \centering
  \caption{Comparison of methods for the stationary Allen--Cahn equation.}
  \label{tab:allen-cahn-results}
  \small
  \renewcommand{\arraystretch}{1.15}
  \begin{tabular}{cccc}
    \toprule
    Method & $E_{L^2}$ & $E_\infty$ & $N_{\mathrm{nl}}$ \\
    \midrule
    PINN & $6.06\times10^{-4}$ & $2.08\times10^{-3}$ & -- \\
    {DGM} & {$3.42\times10^{-4}$} & {$7.87\times10^{-4}$} & {--} \\
    {DRM} & {$2.96\times10^{-3}$} & {$5.79\times10^{-3}$} & {--} \\
    SNN & $5.31\times10^{-8}$ & $1.55\times10^{-7}$ & 22 \\
    OI-SD (present) & $6.67\times10^{-15}$ & $8.55\times10^{-15}$ & 45 \\
    \bottomrule
  \end{tabular}
\end{table}

\FloatBarrier
\subsection{Nonlinear diffusion equation}
\label{sec:experiment-nonlinear-diffusion}

Finally, we consider a quasilinear problem with a solution-dependent diffusion coefficient:
\begin{equation}
  \begin{cases}
    -\nabla\cdot\left((1+u^2)\nabla u\right)=f,
      & \bm x\in\Omega,\\
    u=0, & \bm x\in\partial\Omega.
  \end{cases}
  \label{eq:experiment-nonlinear-diffusion}
\end{equation}
We choose the exact solution
\begin{equation}
  u_{\mathrm{exact}}(x,y)=\sin^2(\pi x)\sin^2(\pi y).
  \label{eq:experiment-nonlinear-diffusion-solution}
\end{equation}
The corresponding right-hand side is
\begin{equation}
  f(x,y)=-\nabla\cdot\left(
    \left(1+u_{\mathrm{exact}}^2(x,y)\right)
    \nabla u_{\mathrm{exact}}(x,y)
  \right).
  \label{eq:experiment-nonlinear-diffusion-source}
\end{equation}
The exact solution satisfies $0\leq u_{\mathrm{exact}}\leq1$, so the corresponding diffusion
coefficient lies in $[1,2]$. In the nonlinear iteration, we take $\mathcal N(u)=0$ and
\begin{equation}
  \mathcal L^{(s)} w=-\nabla\cdot\left(\left(1+(U^{(s)})^2\right)\nabla w\right).
  \label{eq:experiment-nonlinear-diffusion-operator}
\end{equation}
Because $1+(U^{(s)})^2\geq1$, the diffusion operator in every linear subproblem is symmetric positive
definite.

\begin{figure}[!htbp]
  \centering
  \begin{subfigure}[t]{0.45\textwidth}
    \centering
    \includegraphics[width=\linewidth]{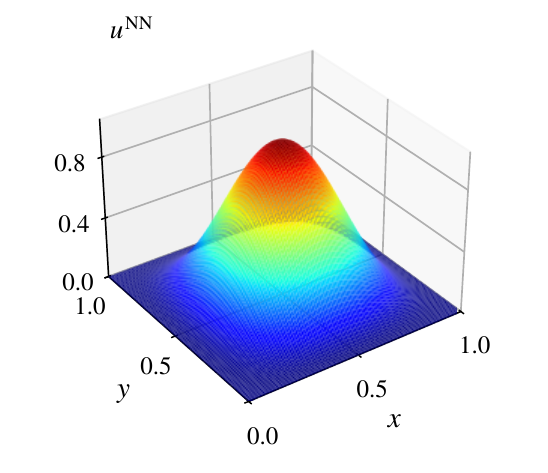}
    \caption{OI-SD}
  \end{subfigure}\hfill
  \begin{subfigure}[t]{0.45\textwidth}
    \centering
    \includegraphics[width=\linewidth]{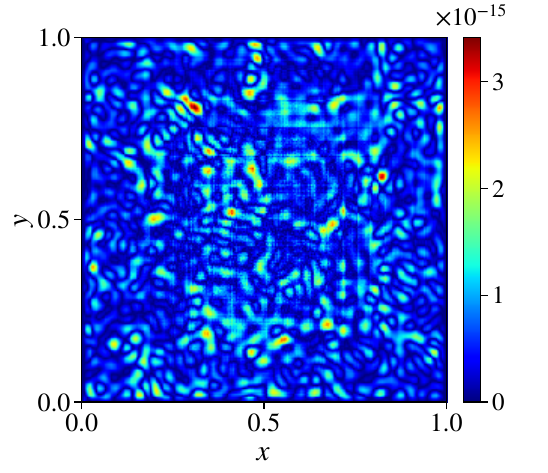}
    \caption{Final absolute error}
  \end{subfigure}
  \caption{Numerical solution and final absolute error obtained with OI-SD using SNN for the nonlinear diffusion equation.}
  \label{fig:nonlinear-diffusion-results}
\end{figure}

Table~\ref{tab:nonlinear-diffusion-results} compares the numerical errors of PINN, {DGM, DRM,} SNN,
and OI-SD. {PINN, DGM, DRM, and SNN yield relative $L^2$ errors of order $10^{-4}$, $10^{-4}$, $10^{-3}$, and $10^{-8}$, respectively.} With OI-SD applied to the linear subproblems,
the relative $L^2$ error falls from $3.96\times10^{-8}$ for SNN alone to $1.84\times10^{-15}$.
The $L^\infty$ error reaches $3.41\times10^{-15}$.
Figure~\ref{fig:nonlinear-diffusion-results} shows the OI-SD solution and the final
absolute error distribution.

\begin{table}[!htbp]
  \centering
  \caption{Comparison of methods for the nonlinear diffusion equation.}
  \label{tab:nonlinear-diffusion-results}
  \small
  \renewcommand{\arraystretch}{1.15}
  \begin{tabular}{cccc}
    \toprule
    Method & $E_{L^2}$ & $E_\infty$ & $N_{\mathrm{nl}}$ \\
    \midrule
    PINN & $7.26\times10^{-4}$ & $3.28\times10^{-3}$ & -- \\
    {DGM} & {$3.88\times10^{-4}$} & {$1.10\times10^{-3}$} & {--} \\
    {DRM} & {$1.57\times10^{-3}$} & {$4.16\times10^{-3}$} & {--} \\
    SNN & $3.96\times10^{-8}$ & $1.92\times10^{-7}$ & 9 \\
    OI-SD (present) & $1.84\times10^{-15}$ & $3.41\times10^{-15}$ & 15 \\
    \bottomrule
  \end{tabular}
\end{table}

\FloatBarrier
\section{Conclusion}
\label{sec:conclusion}

We have developed an operator iteration method based on neural networks with steepest descent for elliptic
problems. {OI-SD uses a neural network-based method to construct a search direction and determines
the step size by minimizing the energy functional along that direction.} The  direction is
computed through an auxiliary elliptic problem, avoiding the accumulation of high-order spatial
derivatives in successive direct residual directions. The method does not depend on a particular
neural network-based method solving the auxiliary problem. SNN,  DGM, DRM, and PINN can be used to solve these auxiliary problems.
The numerical experiments cover linear and nonlinear elliptic problems. The results demonstrate the effectiveness of
{OI-SD} and show that the method can attain errors at the level of machine precision.
\section*{Funding}

This work is partially supported by the Science Challenge Project (No. TZ2026004) and the National Natural Science Foundation of China (No. 12671522).

\section*{CRediT authorship contribution statement}

\textbf{Zhaodong Xu:} Methodology, Software, Writing -- original draft.
\textbf{Bai Long:} Software.
\textbf{Xiaoying Dai:} Methodology.
\textbf{Zhiqiang Sheng:}  Conceptualization, Methodology, Supervision, Funding acquisition, Writing -- review \& editing.

\section*{Declaration of competing interest}

The authors declare no competing interests.

\section*{Declaration of generative AI and AI-assisted technologies in the writing process}

{The authors used DeepSeek to improve the English language and readability of the manuscript.}
All AI-assisted revisions were reviewed and edited by the authors, who take full responsibility for the final manuscript.

\section*{Data availability}

The data supporting the findings of this study are available from the corresponding author upon reasonable request.

\section*{Acknowledgments}

The authors thank Yi Sun of the Institute of Applied Physics and Computational Mathematics
and Dr. Pengyuan Liu of Taiyuan University of Technology for helpful discussions.

\end{document}